\documentclass[reqno, 11pt]{amsart}

\usepackage{mathrsfs}
\usepackage{amscd}
\usepackage{amsmath}
\usepackage{mathtools}
\usepackage{latexsym}
\usepackage{amsfonts}
\usepackage{amssymb}
\usepackage{amsthm}
\usepackage{bm}
\usepackage{graphicx}
\usepackage{adjustbox}
\usepackage{float}
\usepackage{needspace}
\usepackage{placeins}
\usepackage{xurl}
\usepackage[font=footnotesize,labelfont=bf]{caption}
\usepackage{etoolbox}
\usepackage{hyperref}
\usepackage[nameinlink, noabbrev]{cleveref}
\usepackage{empheq}
\usepackage{booktabs, longtable, array}
\usepackage{enumitem}
\usepackage{makecell}
\usepackage{multirow}
\usepackage{color,xcolor}
\usepackage{tikz}

\usepackage[ruled,linesnumbered]{algorithm2e}

\SetKwInput{KwIn}{Input}
\SetKwInput{KwOut}{Output}
\SetAlgoCaptionSeparator{.}
\makeatletter
\patchcmd{\KwIn}{\algocf@typo:}{\algocf@typo}{}{}
\patchcmd{\KwOut}{\algocf@typo:}{\algocf@typo}{}{}
\makeatother
\SetKw{Return}{return}
\SetKw{Break}{break}
\DontPrintSemicolon
\SetAlgoNoLine
\SetAlgoNlRelativeSize{-1}
\SetAlFnt{\footnotesize}

\usetikzlibrary{arrows.meta, positioning, shapes.geometric}

\setlist{nosep, leftmargin=2em}
\AtBeginEnvironment{table}{\footnotesize}
\AtBeginEnvironment{longtable}{\footnotesize}
\AtBeginEnvironment{tabular}{\footnotesize}
\AtBeginEnvironment{tabular*}{\footnotesize}

\numberwithin{equation}{section}

\theoremstyle{plain}
\newtheorem{theorem}{Theorem}[section]
\newtheorem{lemma}[theorem]{Lemma}
\newtheorem{proposition}[theorem]{Proposition}
\newtheorem{corollary}[theorem]{Corollary}
\theoremstyle{definition}

\newtheorem{assumption}[theorem]{Assumption}

\hypersetup{hidelinks}
\crefname{theorem}{Theorem}{Theorems}
\crefname{lemma}{Lemma}{Lemmas}
\crefname{proposition}{Proposition}{Propositions}
\crefname{corollary}{Corollary}{Corollaries}
\crefname{definition}{Definition}{Definitions}
\crefname{assumption}{Assumption}{Assumptions}
\crefname{remark}{Remark}{Remarks}
\crefname{equation}{Equation}{Equations}
\crefname{section}{Section}{Sections}
\crefname{figure}{Figure}{Figures}
\crefname{table}{Table}{Tables}

\DeclareMathOperator{\dist}{dist}
\newcommand{\dd}{\,\mathrm d}
\newcommand{\R}{\mathbb R}

\newcommand{\Nop}{\mathcal N}

\newcommand{\norm}[1]{\left\lVert #1\right\rVert}

\newcommand{\dual}[2]{\left\langle #1, #2\right\rangle}

\newcommand{\btheta}{\bm\theta}
\newcommand{\bmeta}{\bm\eta}

\newcommand{\F}{\mathcal F}
\newcommand{\Y}{\mathcal Y}
\newcommand{\YH}{\mathcal Y_H}
\newcommand{\Yobs}{\mathcal Y_{\rm obs}}
\newcommand{\Pad}{\Theta_{\rm ad}}

\newcounter{chacalgorithm}
\newcounter{algline}

\title[Inverse potential problems for phase field systems]{Inverse potential problems for coupled Cahn--Hilliard--Allen--Cahn phase field systems}
\author{Yurou Ma}
\address{School of Mathematical Sciences, Zhejiang University, Hangzhou, People's Republic of China}
\email{yrma@zju.edu.cn}

\author{Yuxuan Gong*}
\address{School of Mathematical Sciences, Zhejiang University of Technology, Hangzhou, People's Republic of China}
\email{yxgong@zjut.edu.cn}

\author{Xiang Xu}
\address{School of Mathematical Sciences, Zhejiang University, Hangzhou, People's Republic of China}
\email{xxu@zju.edu.cn}


\begin{document}

\begin{abstract}
This paper investigates the recovery of a shared potential in coupled Cahn--Hilliard--Allen--Cahn (CH--AC) phase field equations from a single terminal snapshot. The potential appears nonlinearly in both the chemical potential and the variational derivative with respect to the phase field. 
For the forward problem, we prove uniqueness and
Lipschitz stability of solutions for admissible potential classes. 
For the inverse problem, local Lipschitz stability for the recovery of the potential is established provided that the joint sensitivity Gram matrix is positive definite.
Short-time sensitivity estimates provide sufficient conditions on the initial data for this positive definiteness.
Furthermore, we show the uniform convergence of
the discrete sensitivity map, which implies the positive definiteness of the discrete Gram matrix and yields discrete local Lipschitz stability. 
Numerical examples demonstrate accurate recovery of both terminal phase fields and the potential under noiseless and perturbed observations.
\end{abstract}

\maketitle

\section{Introduction}
\label{sec:introduction}

Phase field models describe microstructure evolution through variational free energy dissipation. By replacing sharp interfaces with diffuse transition layers, they provide a flexible framework for phase separation, precipitation, creep, and microstructure evolution under external fields \cite{ChenZhao2022Thermodynamics,Zhao2023MetallicAlloys,WangBoussinotHuterBrenerSpatschek2020Dendritic,LiuZhaoZhangLuWangZhang2022Precipitation}. Beyond microstructure modeling, phase field formulations are also used in topology optimization \cite{ChenDongWangWang2026}. Two basic phase field equations are commonly used. The Allen--Cahn (AC) equation is
\begin{equation*}
    \partial_t\phi=-L\frac{\delta \mathcal E}{\delta\phi},
\end{equation*}
and the Cahn--Hilliard (CH) equation is
\begin{equation*}
    \partial_t c=M\Delta\mu,
    \qquad
    \mu=\frac{\delta \mathcal E}{\delta c}.
\end{equation*}
The former describes relaxation of a nonconserved order parameter through an $L^2$ gradient flow, whereas the latter describes evolution of a conserved concentration variable through an $H^{-1}$ gradient flow \cite{CahnHilliard1958,AllenCahn1979}.

A single phase field equation is often insufficient for describing microstructure evolution in multicomponent or multiphase materials. A single CH equation conserves mass and captures solute redistribution, but it does not describe local structural phase transformation. A single AC equation captures local phase ordering, but it does not conserve concentration. In superalloy modeling, precipitation, solidification, and related alloy microstructure evolution are affected by both concentration redistribution and local phase ordering. This motivates coupled phase field systems in which these mechanisms are represented in one variational structure.

\begin{samepage}
In this work, we study an inverse problem for a coupled Cahn--Hilliard--Allen--Cahn (CH--AC) system,
\begin{equation*}
\begin{aligned}
    \partial_t c&=M\Delta\mu,
    \qquad \mu=-\kappa_c\Delta c+f_c(c,\phi),\\
    \partial_t\phi&=L\kappa_\phi\Delta\phi-Lf_\phi(c,\phi),
\end{aligned}
\end{equation*}
\end{samepage}
where $f(c,\phi)$ is the potential of the coupled system. The inverse question is whether this potential can be inferred from a terminal observation of the coupled phase fields. This setting is substantially different from two independent inverse problems because the observed pair $(c(T),\phi(T))$ is generated by a genuinely coupled nonlinear evolution.

The forward theory and numerical approximation of phase field equations have been extensively studied. Classical CH and AC equations have led to a rich theory of well-posedness, energy dissipation, numerical schemes, optimal control, and parameter identification \cite{Wu2022Review,KahleLam2020}.
More recently, coupled CH--AC systems have attracted attention in connection with cross kinetic coupling, stability analysis, structure preserving discretizations, viscoelastic couplings, and learning based solvers \cite{BrunkEggerOyedejiYangXu2024,BrunkEggerHabrich2024,AgostiColliGarckeRocca2023,ChenLucariniMaChenCui2025}. These studies show that coupled CH--AC dynamics are physically relevant and mathematically nontrivial because they combine a fourth order conserved evolution with a second order nonconserved operator. However, most existing studies consider forward problems which assume the potential as a prescribed model input.

In practical experiments, the potential and gradient energy coefficients may depend on composition and temperature, while their calibration may be affected by incomplete experimental information. They may also be uncertain when only a terminal microstructure snapshot is available. Therefore, recovering energetic information from observed morphologies is relevant for model calibration, material design, and uncertainty quantification. The inverse problem is to determine whether the potential can be recovered from a terminal observation of the coupled phase fields. This setting
is substantially different from two independent inverse problems in each single
CH or AC system, because the observed pair $(c(T), \phi(T))$ is generated by a
genuinely coupled nonlinear evolution. Existing inverse studies for phase field models mainly concern a single CH-type or AC-type equation \cite{RoccaScarpaSignori2021,FrigeriLamSignori2022,WangJinHuang2024,BaoMaGong2025}. These works establish admissibility frameworks and stability estimates. 
Ni and Lai \cite{NiLai2024InversePotential} established uniqueness for a nonlinear term in the concentration equation of a coupled CH--AC system using higher order linearization of measurements involving the concentration and its time derivative.

The inverse problem considered here concerns the recovery of a shared potential within a finite-dimensional admissible class from a single terminal observation $(c(T),\phi(T))$ with prescribed initial data. Since the potential enters both evolution equations, the terminal sensitivity has two coupled components. The intersection of their kernels determines whether the terminal sensitivity operator has full column rank, which provides the basis for the local stability analysis.

\iffalse
Several analytical difficulties arise in this problem. The coupled system combines an $H^{-1}$ gradient flow for a conserved variable and an $L^2$ gradient flow for a nonconserved variable. The natural weak stability metric is therefore $H^{-1}\times L^2$, while terminal data used in reconstruction may require stronger norms. The same potential affects both equations simultaneously, so perturbations of the potential propagate through a coupled nonlinear mechanism. Moreover, one terminal snapshot does not imply identifiability without additional assumptions. The inverse problem is therefore studied under admissibility assumptions on the potential.
\fi

In this paper, we develop a stability and reconstruction framework for inverse potential problems in coupled CH--AC phase field systems. We first establish well-posedness and Lipschitz stability for the coupled forward problem, together with the strong regularity required for terminal data and sensitivity analysis. We formulate the inverse problem as a least squares problem over an admissible class of potentials. To characterize identifiability, we establish the coupled sensitivity system and prove Fr\'echet differentiability of the terminal observation map. 
Positive definiteness of the joint sensitivity Gram matrix yields local Lipschitz stability for the recovered parameters and potentials. %%Injectivity of the initial response operator ensures this positive definiteness for sufficiently small positive observation times.
%%Unlike regularization based stability arguments, our analysis derives local Lipschitz stability for the recovered parameters and potentials directly from the positive definiteness of the joint terminal sensitivity Gram matrix.
%%Positive definiteness of the joint sensitivity Gram matrix implies local Lipschitz stability for the recovered parameters and potential. 
We further derive short-time asymptotics of the terminal sensitivity map and establish sufficient conditions for positive definiteness of the joint sensitivity Gram matrix, including explicit conditions on the initial data for a polynomial potential class.
At the discrete level, we prove uniform approximation of
the observation and sensitivity maps. The derivative estimate transfers
the full column rank condition to sufficiently fine discretizations and
yields uniform discrete local Lipschitz stability, which leads to the
reconstruction error estimate.
Scaled Levenberg--Marquardt (LM) methods compute the reconstruction. Numerical examples for two admissible potential classes illustrate the recovery of terminal phase fields and potentials at the tested discretization and noise levels.

The rest of the paper is organized as follows. \Cref{sec:model_free_energy} introduces the coupled CH--AC model. \Cref{sec:forward_wellposed} proves well-posedness of the forward problem. \Cref{sec:inverse_wellposed} derives the coupled sensitivity system and establishes local Lipschitz stability through the joint sensitivity Gram matrix. \Cref{sec:fem_discrete} proves uniform discrete local Lipschitz stability and a reconstruction error estimate. \Cref{sec:numerics} reports numerical examples for two admissible potential classes and eigenvalue and condition number analysis of the joint discrete sensitivity Gram matrix. \Cref{sec:conclusion} concludes the paper.

\section{Model problem}
\label{sec:model_free_energy}

This section introduces the coupled CH--AC system and the finite-dimensional admissible class of potentials.

\subsection{Coupled CH--AC system}

We consider a two-dimensional material section during phase separation, with concentration $c$, nonconserved order parameter $\phi$, and chemical potential $\mu$. Let $\Pad\subset\R^p$ be a nonempty, compact, and convex admissible set. Set $Q_T=\Omega\times(0,T)$. The Helmholtz free energy functional is
\begin{equation}
\label{eq:free_energy_functional}
    \mathcal E_{\btheta}(c,\phi)
    =\int_\Omega\left\{
        \frac{\kappa_c}{2}|\nabla c|^2
        +\frac{\kappa_\phi(\btheta)}{2}|\nabla\phi|^2
        +f(c,\phi;\btheta)
    \right\}\dd x.
\end{equation}

The homogeneous Neumann boundary conditions impose zero flux, and the concentration equation conserves the total solute mass. The coupled CH--AC equations are as follows.
\begin{subequations}
\label{eq:cont_model}
\begin{empheq}[left=\empheqlbrace]{align}
    \partial_t c &= M\Delta\mu &&\text{in }Q_T,\\
    \mu&=-\kappa_c\Delta c+f_c(c,\phi;\btheta) &&\text{in }Q_T,\\
    \partial_t\phi&=L\kappa_\phi(\btheta)\Delta\phi-Lf_\phi(c,\phi;\btheta) &&\text{in }Q_T,\\
    \partial_n c&=\partial_n\mu=\partial_n\phi=0 &&\text{on }\partial\Omega\times(0,T),\\
    c(0)&=c_0,
    \qquad
    \phi(0)=\phi_0 &&\text{in }\Omega.
\end{empheq}
\end{subequations}
Here $M>0$ is the mobility, $L>0$ is the kinetic relaxation coefficient, $\kappa_c$ is the concentration gradient energy coefficient, and $\kappa_\phi(\btheta)$ is the phase gradient energy coefficient. 
More precisely, the admissible potential takes the form
\begin{equation}
\label{eq:admissible_potential}
    f(c,\phi;\btheta)
    =f_0(c,\phi)+\sum_{\ell=1}^{p_b}\theta_\ell\psi_\ell(c,\phi),
    \qquad 1\le p_b\le p.
\end{equation}
Here $f_0$ and the linearly independent functions $\psi_\ell$ are prescribed.
The parameter vector consists of the $p_b$ potential coefficients and, when unknown, the additional parameter $\kappa_\phi$.

For the terminal states $(c(T),\phi(T))$, we consider two types of
observations. For an $L^2$ terminal observation, set
\begin{equation}
\label{eq:L2_observation_space}
    \Yobs=L^2(\Omega)\times L^2(\Omega).
\end{equation}
For a weighted $H^1$ type terminal observation, set
\begin{equation}
\label{eq:YH_space_def}
    \Yobs=\YH=H^1(\Omega)\times H^1(\Omega),
\end{equation}
equipped with the norm
\begin{equation}
\label{eq:H1_norm}
\begin{aligned}
    \norm{(u,\psi)}_{\YH}^2
    =&\,w_c\norm{u}_{L^2(\Omega)}^2
    +w_{\nabla c}\norm{\nabla u}_{L^2(\Omega)}^2\\
    &+w_\phi\norm{\psi}_{L^2(\Omega)}^2
    +w_{\nabla\phi}\norm{\nabla\psi}_{L^2(\Omega)}^2,
\end{aligned}
\end{equation}
where $w_c,w_\phi,w_{\nabla c},w_{\nabla\phi}>0$. We consider the following two inverse problems.
To separate the identification of the potential from
the fourth order regularization in the Cahn--Hilliard equation,
we treat $\kappa_c$ as known in both inverse problems.

\noindent\textbf{Inverse Problem I.}
Given a single terminal observation
$y^\delta=(c^\delta(T),\phi^\delta(T))\in
L^2(\Omega)\times L^2(\Omega)$ and known $\kappa_\phi$,
recover the admissible potential
$f(c,\phi;\btheta)$ in \eqref{eq:admissible_potential},
or equivalently its coefficient vector
$\btheta=(\theta_1,\ldots,\theta_{p_b})\in\Pad$,
where $p=p_b$.

\medskip
\noindent\textbf{Inverse Problem II.}
Given a single terminal observation
$y^\delta=(c^\delta(T),\phi^\delta(T))\in\YH$,
equipped with the weighted $H^1$ norm in
\eqref{eq:H1_norm}, jointly recover the
admissible potential and the
unknown phase gradient coefficient $\kappa_\phi$.
The parameter vector is
$\btheta=(\theta_1,\ldots,\theta_{p_b},\kappa_\phi)
\in\Pad$, where $p=p_b+1$.

\subsection{Preliminaries}

\begin{assumption}
\label[assumption]{ass:standing}
\leavevmode\par
\begin{enumerate}[label=(A\arabic*)]

    \item
    $\Omega\subset\R^2$ is a bounded, connected, convex domain,
    $M,L,\kappa_c>0$.

    \item
    The map $\kappa_\phi$ is defined on an open neighborhood $U_\Theta$ of $\Pad$, belongs to $C^{1,1}(U_\Theta)$, and satisfies
    \[
        0<\underline\kappa_\phi
        \le \kappa_\phi(\btheta)
        \le \overline\kappa_\phi,
        \qquad \btheta\in U_\Theta.
    \]

    \item
    Let $B_R\Subset\mathbb R^2$ be a bounded open set of state pairs $(c,\phi)$. There exists a bounded open set $U_R$ such that $
    B_R\Subset U_R\Subset\mathbb R^2,$
    and $
    f\in C^4(U_R\times U_\Theta).$
\end{enumerate}
\end{assumption}

\begin{lemma}[Smooth extension of the potential]
\label[lemma]{lem:smooth_extension}
There exists $\widehat f^R\in C^4(\R^2\times U_\Theta)$ such that
\begin{equation*}
    \widehat f^R(c,\phi;\btheta)=f(c,\phi;\btheta),
    \qquad (c,\phi,\btheta)\in B_R\times\Pad,
\end{equation*}
and
\begin{equation*}
    \max_{|\alpha|+|\beta|\le 4}
    \sup_{(c,\phi,\btheta)\in\R^2\times\Pad}
    \left|\partial_{(c,\phi)}^\alpha\partial_{\btheta}^\beta
    \widehat f^R(c,\phi;\btheta)\right|<\infty.
\end{equation*}
\end{lemma}
\begin{proof}
Choose $\zeta_R\in C_c^\infty(U_R)$ with $\zeta_R=1$ on $B_R$, set
\[
    \widehat f^R(c,\phi;\btheta)=\zeta_R(c,\phi)f(c,\phi;\btheta)
\]
on $U_R\times U_\Theta$, and extend it by zero outside $U_R$. The assertions follow from \cref{ass:standing}.
\end{proof}

Let $V=H^1(\Omega)$ and $V'=H^1(\Omega)'$. The weak formulation of \cref{eq:cont_model} is, for all $v,w,z\in V$ and a.e. $t\in(0,T)$,
\begin{subequations}
\label{eq:weak_form_v3}
\begin{empheq}[left=\empheqlbrace]{align}
    \dual{\partial_t c}{v}+M(\nabla\mu,\nabla v)&=0,\\
    (\mu,w)-\kappa_c(\nabla c,\nabla w)-(f_c(c,\phi;\btheta),w)&=0,\\
    (\partial_t\phi,z)+L\kappa_\phi(\btheta)(\nabla\phi,\nabla z)+L(f_\phi(c,\phi;\btheta),z)&=0.
\end{empheq}
\end{subequations}

\section{Well-posedness of the forward problem}
\label{sec:forward_wellposed}
\begingroup
\setlength{\parskip}{2pt}
\setlength{\jot}{2pt}

\begin{theorem}[Existence of weak solutions]
\label{thm:weak_existence_v3}
Let $c_0,\phi_0\in H^1(\Omega)$. For any $\btheta\in\Pad$, \cref{eq:weak_form_v3} has a weak solution $(c,\mu,\phi)$ when $f$ is replaced by $\widehat f^R$. The same conclusion holds for $f$ on every interval on which $(c,\phi)$ remains in $B_R$. The solution satisfies
\begin{equation*}
\begin{aligned}
    &c,\phi\in L^\infty(0,T;H^1(\Omega)),
    \qquad
    \mu\in L^2(0,T;H^1(\Omega)),\\
    &\partial_t c\in L^2(0,T;H^1(\Omega)'),
    \qquad
    \partial_t\phi\in L^2(0,T;L^2(\Omega)),\\
    &c,\phi\in C([0,T];L^2(\Omega)).
\end{aligned}
\end{equation*}
\end{theorem}

\begin{proof}
For the Galerkin approximation, testing the three equations by $\mu_n$, $\partial_t c_n$, and $\partial_t\phi_n/L$ yields
\[
    \widehat{\mathcal E}_{\btheta}^{R}(c_n(t),\phi_n(t))
    +M\int_0^t\|\nabla\mu_n\|_{L^2}^2\dd s
    +\frac1L\int_0^t\|\partial_t\phi_n\|_{L^2}^2\dd s
    =\widehat{\mathcal E}_{\btheta}^{R}(c_n(0),\phi_n(0)),
\]
where $\widehat{\mathcal E}_{\btheta}^R$ is given by \cref{eq:free_energy_functional} with $f=\widehat f^R$. Together with the phase $L^2$ estimate and conservation of the mean of $c_n$, the identity yields the required uniform bounds. The chemical potential relation controls the mean of $\mu_n$, while the concentration equation provides the corresponding time derivative estimate. Aubin--Lions--Simon compactness permits passage to the limit. The time derivative bounds and the $L^2(0,T;V)$ bounds give continuity in $L^2(\Omega)$.
\end{proof}

For the stability analysis, define the zero-mean space $
    \dot V
    =
    \left\{
        v\in H^1(\Omega):
        \int_\Omega v\dd x=0
    \right\}.$
For $r\in\dot V'$, let $\Nop r\in\dot V$ denote the unique solution of $
    (\nabla\Nop r,\nabla\chi)
    =
    \dual{r}{\chi},$
    $ \forall\chi\in\dot V.$
Set $
    \norm{r}_{-1}^2
    =
    \dual{r}{\Nop r}
    =
    \norm{\nabla\Nop r}_{L^2(\Omega)}^2.$

\begin{theorem}[Uniqueness and Lipschitz stability of weak solutions]
\label{thm:forward_stability_v3}
Under \cref{ass:standing}, let two weak solutions of the system with the smooth extension correspond to parameters $\btheta_i\in\Pad$ and initial data $(c_{0,i},\phi_{0,i})$, $i=1,2$. The same estimate applies to the original potential on every interval on which both state pairs remain in $B_R$. Set
\begin{equation*}
    r=c_1-c_2,
    \qquad \psi=\phi_1-\phi_2,
    \qquad \rho=\mu_1-\mu_2,
    \qquad \delta\btheta=\btheta_1-\btheta_2.
\end{equation*}
If $\int_\Omega r(0)\dd x=0$, then there exists a constant $C_T>0$ such that
\begin{equation}
    \sup_{0\le t\le T}\left\{\norm{r(t)}_{-1}^2+\norm{\psi(t)}_{L^2}^2\right\}
    \le C_T\left(\norm{r(0)}_{-1}^2+\norm{\psi(0)}_{L^2}^2+|\delta\btheta|^2\right).
    \label{eq:forward_lipschitz_stability}
\end{equation}
In particular, if $\btheta_1=\btheta_2$ and the initial data are the same, then the weak solution is unique.
For fixed initial data, the terminal states depend continuously on the parameter in $L^2(\Omega)^2$.
\end{theorem}
\begin{proof}
The zero-mean property allows testing the concentration difference equation with $\Nop r$. By combining this with the phase difference
equation tested by $\psi$, and applying the zero-mean interpolation inequality and Young's inequality, we obtain, for some $\gamma_{\rm stab}>0$,
\[
\begin{aligned}
    &\frac{\dd}{\dd t}\left(\norm{r}_{-1}^2+\norm{\psi}_{L^2}^2\right)
    +\gamma_{\rm stab}\left(\norm{\nabla r}_{L^2}^2+\norm{\nabla\psi}_{L^2}^2\right) \le C\left(\norm{r}_{-1}^2+\norm{\psi}_{L^2}^2+|\delta\btheta|^2\right).
\end{aligned}
\]
Gronwall's inequality proves \cref{eq:forward_lipschitz_stability}. For fixed initial data, 
\[
    \norm{r(T)}_{L^2}^2
    \le C\norm{r(T)}_{-1}\norm{\nabla r(T)}_{L^2}
\]
implies continuity of the concentration field in $L^2(\Omega)$. The phase estimate implies continuity directly in $L^2(\Omega)$.
\end{proof}

\Needspace{6\baselineskip}
\begin{theorem}[Existence and stability of strong solutions]
\label{thm:strong_solution_conditional}
Let $A=-\Delta_N$ be the Neumann Laplacian on $L^2(\Omega)$, with
\[
    D(A)=H_N^2(\Omega)=\{u\in H^2(\Omega):\partial_n u=0\text{ on }\partial\Omega\}.
\]
Under \cref{ass:standing}, assume that $c_0,\phi_0\in D(A)$ and
\[
    (c_0,\phi_0)(\overline\Omega)\Subset B_R.
\]
For every fixed $\btheta\in\Pad$, there exists $T_*>0$ such that \cref{eq:cont_model} has a unique strong solution satisfying
\begin{equation*}
\begin{aligned}
    &c\in L^\infty(0,T_*;D(A))\cap L^2(0,T_*;D(A^2)),
    &&\partial_t c\in L^2(0,T_*;L^2(\Omega)),\\
    &\phi\in L^\infty(0,T_*;D(A))\cap L^2(0,T_*;D(A^{3/2})),
    &&\partial_t\phi\in L^2(0,T_*;D(A^{1/2})),\\
    &\mu=\kappa_cAc+f_c(c,\phi;\btheta)\in L^2(0,T_*;D(A)).
\end{aligned}
\end{equation*}
Moreover, $c,\phi\in C([0,T_*];D(A))$. A strong solution on $[0,T)$ extends beyond $T$ if 
\begin{equation}
\begin{aligned}
    &\sup_{0\le t<T}\{\norm{c(t)}_{D(A)}+\norm{\phi(t)}_{D(A)}\}\le C_T,\\
    &\operatorname*{ess\,inf}_{(x,t)\in Q_T}
    \dist\bigl((c(x,t),\phi(x,t)),\partial B_R\bigr)\ge d_T>0.
\end{aligned}
\label{eq:global_strong_assumption}
\end{equation}
If the strong solution associated with $\btheta^\dagger\in\operatorname{int}(\Pad)$ satisfies these bounds on $[0,T]$, then there exists an open parameter neighborhood $U_\dagger$ with
\[
    \btheta^\dagger\in U_\dagger,
    \qquad
    \overline U_\dagger\Subset\operatorname{int}(\Pad),
\]
such that every $\btheta\in\overline U_\dagger$ generates a strong solution on $[0,T]$ with uniform strong bounds. For fixed initial data and $\btheta_1,\btheta_2\in\overline U_\dagger$,
\begin{equation*}
\begin{aligned}
    &\norm{c_1-c_2}_{L^\infty(0,T;D(A))}
    +\norm{c_1-c_2}_{L^2(0,T;D(A^2))}
    +\norm{\mu_1-\mu_2}_{L^2(0,T;D(A))}\\
    &\quad+\norm{\phi_1-\phi_2}_{L^\infty(0,T;D(A))}
    +\norm{\phi_1-\phi_2}_{L^2(0,T;D(A^{3/2}))}
    \le C_\dagger|\btheta_1-\btheta_2|.
\end{aligned}
\end{equation*}
\end{theorem}

\begin{proof}
We first use the extension $\widehat f^R$ and equip $D(A)$ with $
    \norm{u}_{D(A)}^2
    =
    \norm{u}_{L^2}^2+\norm{Au}_{L^2}^2.$
For $\alpha\in\{c,\phi\}$, the Nemytskii estimates
\cite{RunstSickel1996} imply, on every bounded subset of $D(A)^2$,
\[
\begin{aligned}
    \norm{\widehat f_\alpha^R(u,v;\btheta)}_{D(A)}
    &\le C_K,\\
    \norm{
        \widehat f_\alpha^R(u_1,v_1;\btheta_1)
        -
        \widehat f_\alpha^R(u_2,v_2;\btheta_2)
    }_{D(A)}
    &\le
    C_K\left(
        \norm{u_1-u_2}_{D(A)}
        +\norm{v_1-v_2}_{D(A)}
        +|\btheta_1-\btheta_2|
    \right),
\end{aligned}
\]
uniformly for $\btheta,\btheta_1,\btheta_2\in\Pad$.

Let $V_n$ be the span of the first $n$ Neumann eigenfunctions and let $P_n$ be the $L^2$ projection onto $V_n$. The Galerkin approximation with initial data $(P_nc_0,P_n\phi_0)$ satisfies
\[
\begin{aligned}
    \partial_t c_n+M\kappa_cA^2c_n
    &=-MA P_n
      \widehat f_c^R(c_n,\phi_n;\btheta),\\
    \partial_t\phi_n
    +L\kappa_\phi(\btheta)A\phi_n
    &=-LP_n\widehat f_\phi^R(c_n,\phi_n;\btheta),\\
    \mu_n&=\kappa_cAc_n+P_n\widehat f_c^R(c_n,\phi_n;\btheta).
\end{aligned}
\]

Set
\[
\begin{aligned}
    Y_n
    &=1+\norm{c_n}_{D(A)}^2+\norm{\phi_n}_{D(A)}^2,\\
    D_n
    &=\norm{A^2c_n}_{L^2}^2
      +\norm{A^{3/2}\phi_n}_{L^2}^2.
\end{aligned}
\]
Testing the two evolution equations by
$c_n+A^2c_n$ and $\phi_n+A^2\phi_n$ yields
\[
    \frac{\dd}{\dd t}Y_n+\gamma D_n
    \le C_{Y_*}
    \qquad\text{whenever }Y_n\le Y_*,
\]
where $\gamma>0$ and $C_{Y_*}$ are independent of $n$.

Since $Y_n(0)\le Y_0:=1+\norm{c_0}_{D(A)}^2+\norm{\phi_0}_{D(A)}^2$, taking $Y_*=2Y_0$ and $T_0>0$ sufficiently small gives
\[
\begin{aligned}
    &\sup_{0\le t\le T_0}Y_n(t)
    +\int_0^{T_0}D_n(t)\dd t
    \le C,\\
    &\norm{\partial_t c_n}_{L^2(0,T_0;L^2)}
    +\norm{\partial_t\phi_n}_{L^2(0,T_0;D(A^{1/2}))}
    +\norm{\mu_n}_{L^2(0,T_0;D(A))}
    \le C.
\end{aligned}
\]
The Aubin--Lions--Simon theorem \cite{Simon1987} gives strong convergence in $L^2(0,T_0;D(A))$ for both states, which permits passage to the limit. Hilbert scale interpolation gives $c,\phi\in C([0,T_0];D(A))$. Since $D(A)\hookrightarrow C(\overline\Omega)$ and the initial range is compactly contained in $B_R$, the state remains in $B_R$ on some $[0,T_*]$. Thus $\widehat f^R=f$ along this solution.

For two strong solutions, write $r=c_1-c_2$, $\eta=\phi_1-\phi_2$, $\delta\btheta=\btheta_1-\btheta_2$, and use $\delta$ for the corresponding coefficient differences. Then
\[
\begin{aligned}
    \partial_t r+M\kappa_cA^2r
    &=-MA\,\delta\widehat f_c^R,\\
    \partial_t\eta
    +L\kappa_\phi(\btheta_1)A\eta
    &=-L\,\delta\widehat f_\phi^R
      -L\delta\kappa_\phi A\phi_2.
\end{aligned}
\]
On a common interval where the state $D(A)$ norms are bounded by $K$, testing by $r+A^2r$ and $\eta+A^2\eta$ gives
\[
    \frac{\dd}{\dd t}E+\gamma D
    \le
    C_KE
    +C_K|\delta\btheta|^2
    \left(
        1+\norm{A^{3/2}\phi_2}_{L^2}^2
    \right),
\]
where
\[
    E
    =
    \norm{r}_{D(A)}^2+\norm{\eta}_{D(A)}^2,
    \qquad
    D
    =
    \norm{A^2r}_{L^2}^2
    +\norm{A^{3/2}\eta}_{L^2}^2.
\]
For fixed initial data, $E(0)=0$, and Gronwall's inequality yields
\[
\begin{aligned}
    \sup_{0\le t\le S}E(t)
    +\int_0^S D(t)\dd t
    \le
    C_{K,T}|\delta\btheta|^2
    \left(
        1+
        \norm{A^{3/2}\phi_2}_{L^2(0,S;L^2)}^2
    \right)
\end{aligned}
\]
on every common interval $[0,S]\subset[0,T]$. This proves uniqueness. The chemical potential relation gives its difference bound in $L^2(0,S;D(A))$.

The local construction can be restarted while the $D(A)$ norms remain bounded and the state stays a positive distance from $\partial B_R$, proving the continuation criterion. For the reference solution, let $K^\dagger$ and $d^\dagger>0$ denote these two bounds in \cref{eq:global_strong_assumption}. Fix $K>K^\dagger$. The difference estimate gives a constant $C_{\rm stab}$ such that the $L^\infty D(A)$ state difference is at most $C_{\rm stab}|\btheta-\btheta^\dagger|$ on every common interval with state bound $K$. Choose $\rho$ with $\overline{B_\rho(\btheta^\dagger)}\Subset\operatorname{int}(\Pad)$ and
\[
 C_{\rm stab}\rho<\min\{K-K^\dagger,d^\dagger/(2C_{\rm emb})\},
\]
where $C_{\rm emb}$ is the norm of $D(A)\hookrightarrow C(\overline\Omega)$. A first exit argument and continuation give the uniform strong solutions on $[0,T]$. Choose $U_\dagger$ so that its closure lies inside this ball. The difference estimate then yields all the asserted parameter bounds.

\end{proof}

\section{Well-posedness of the inverse problem}
\label{sec:inverse_wellposed}

Fix $\btheta^\dagger$ and the strong solution neighborhood $U_\dagger$ from \cref{thm:strong_solution_conditional}. The terminal observation map for the original potential is
\begin{equation}
\label{eq:parameter_to_observation_map}
    \F(\btheta)
    =
    (c_{\btheta}(T),\phi_{\btheta}(T)),
    \qquad \btheta\in\overline U_\dagger.
\end{equation}
For either observation norm, the local least squares functional on $\overline U_\dagger$ is
\begin{equation}
    j^\delta(\btheta)
    =
    \frac12
    \norm{\F(\btheta)-y^\delta}_{\Yobs}^2.
    \label{eq:tikh_v3}
\end{equation}
The functional $j^\delta$ attains a minimum on $\overline U_\dagger$ by continuity of $\F$ and compactness of $\overline U_\dagger$.

For $v\in\R^p$, let $(z_v,\xi_v,\chi_v)$ be the concentration, chemical potential, and phase variations. Set
$f_{\alpha\btheta}v=\nabla_{\btheta}f_\alpha(c,\phi;\btheta)\cdot v$ for $\alpha\in\{c,\phi\}$ and
$\delta\kappa_{\phi,v}=\nabla_{\btheta}\kappa_\phi(\btheta)\cdot v$.
For Inverse Problem I, $\delta\kappa_{\phi,v}=0$.

The coupled sensitivity system is
\begin{subequations}
\label{eq:continuous_sensitivity}
\begin{empheq}[left=\empheqlbrace]{align}
    (\partial_t z_v,a)
    +M(\nabla\xi_v,\nabla a)&=0,\\
    (\xi_v,w)
    -\kappa_c(\nabla z_v,\nabla w)
    -(f_{cc}z_v+f_{c\phi}\chi_v+f_{c\btheta}v,w)&=0,\\
    (\partial_t\chi_v,s)
    +L\kappa_\phi(\btheta)(\nabla\chi_v,\nabla s)
    +L(f_{\phi c}z_v+f_{\phi\phi}\chi_v+f_{\phi\btheta}v,s)
    +L\delta\kappa_{\phi,v}(\nabla\phi,\nabla s)&=0.
\end{empheq}
\end{subequations}
Here $a,w,s\in H^1(\Omega)$ are arbitrary, the equations hold for
a.e. $t\in(0,T)$, and $
    z_v(0)=\chi_v(0)=0.$

\begin{theorem}[Sensitivity representation and Fr\'echet differentiability]
\label[theorem]{thm:frechet_differentiability}
Let $\btheta^\dagger$ and $U_\dagger$ be as in \cref{thm:strong_solution_conditional}. The map $\F:U_\dagger\to\Yobs$ is Fr\'echet differentiable, with
$\F'(\btheta)v=(z_v(T),\chi_v(T))$ for the solution of \cref{eq:continuous_sensitivity}. For $\btheta,\btheta+v\in U_\dagger$,
\begin{equation}
\label{eq:frechet_quadratic_remainder}
    \norm{\F(\btheta+v)-\F(\btheta)-\F'(\btheta)v}_{\Yobs}
    \le C|v|^2.
\end{equation}
The derivative also satisfies
\begin{equation}
\label{eq:frechet_derivative_lipschitz}
    \norm{\F'(\btheta_1)-\F'(\btheta_2)}_{\mathcal L(\R^p,\Yobs)}
    \le C|\btheta_1-\btheta_2|,
    \qquad \btheta_1,\btheta_2\in U_\dagger.
\end{equation}
\end{theorem}
\begin{proof}
Fix $\btheta\in U_\dagger$ and denote its state by $(c,\mu,\phi)$. The strong bounds are uniform on $\overline U_\dagger$, with all state pairs in $B_R$. The extended potential $\widehat f^R$ agrees with $f$ along these trajectories. Write
\[
\begin{aligned}
    \mathcal X_{c,T}&=L^\infty(0,T;D(A))\cap L^2(0,T;D(A^2)),\\
    \mathcal X_{\phi,T}&=L^\infty(0,T;D(A))\cap L^2(0,T;D(A^{3/2})).
\end{aligned}
\]
Set $a_{\alpha\beta}=f_{\alpha\beta}(c,\phi;\btheta)$ and $b_\alpha=f_{\alpha\btheta}v$, for $\alpha,\beta\in\{c,\phi\}$. Since $H^2(\Omega)$ is an algebra in two dimensions and the states satisfy the Neumann condition,
\[
 \norm{a_{\alpha\beta}u}_{D(A)}\le C\norm{u}_{D(A)},
 \qquad \norm{b_\alpha}_{D(A)}\le C|v|.
\]
Use the Neumann spectral spaces $V_n$ and projections $P_n$ from the strong solution proof. The projected sensitivity equations have zero initial data and
\[
 \xi_n=\kappa_cAz_n+P_n(a_{cc}z_n+a_{c\phi}\chi_n+b_c).
\]
Testing the two evolution equations by $z_n+A^2z_n$ and $\chi_n+A^2\chi_n$, respectively, gives, for $E_n=\norm{z_n}_{D(A)}^2+\norm{\chi_n}_{D(A)}^2$,
\[
 \frac{\dd E_n}{\dd t}
 +\gamma\bigl(\norm{A^2z_n}_{L^2}^2+\norm{A^{3/2}\chi_n}_{L^2}^2\bigr)
 \le CE_n+C|v|^2\bigl(1+\norm{A^{3/2}\phi}_{L^2}^2\bigr).
\]
Gronwall's inequality bounds $z_n$ in $\mathcal X_{c,T}$ and $\chi_n$ in $\mathcal X_{\phi,T}$. The equations also bound $\xi_n$ in $L^2(0,T;D(A))$, $\partial_tz_n$ in $L^2(0,T;L^2)$, and $\partial_t\chi_n$ in $L^2(0,T;D(A^{1/2}))$. Compactness yields a solution of \cref{eq:continuous_sensitivity}. The homogeneous estimate gives uniqueness, and time interpolation gives $z_v,\chi_v\in C([0,T];D(A))$. In particular,
\[
    \norm{z_v}_{\mathcal X_{c,T}}
    +\norm{\xi_v}_{L^2(0,T;D(A))}
    +\norm{\chi_v}_{\mathcal X_{\phi,T}}
    \le C|v|.
\]
For the states at $\btheta$ and $\btheta+v$, set $\delta_v c=c_{\btheta+v}-c_{\btheta}$ and similarly define $\delta_v\mu,\delta_v\phi$. Their strong difference norms are bounded by $C|v|$ by \cref{thm:strong_solution_conditional}.
Define
\[
    r_c=\delta_v c-z_v,
    \qquad
    r_\mu=\delta_v\mu-\xi_v,
    \qquad
    r_\phi=\delta_v\phi-\chi_v.
\]
For $\alpha\in\{c,\phi\}$, define
\[
\begin{aligned}
 \mathcal R_\alpha={}&f_\alpha(c+\delta_v c,\phi+\delta_v\phi;\btheta+v)
 -f_\alpha(c,\phi;\btheta)\\
 &-f_{\alpha c}\delta_v c-f_{\alpha\phi}\delta_v\phi-f_{\alpha\btheta}v.
\end{aligned}
\]
The coefficient remainder is
\[
\begin{aligned}
\mathcal R_\kappa={}&
\left[
\kappa_\phi(\btheta+v)-\kappa_\phi(\btheta)
-\nabla_{\btheta}\kappa_\phi(\btheta)\cdot v
\right]\nabla\phi +
\left[
\kappa_\phi(\btheta+v)-\kappa_\phi(\btheta)
\right]\nabla(\delta_v\phi).
\end{aligned}
\]
The uniform derivative bounds yield
\[
    \norm{\mathcal R_c}_{L^2(0,T;H^1)}
    +\norm{\mathcal R_\phi}_{L^2(Q_T)}
    +\norm{\mathcal R_\kappa}_{L^2(0,T;H^1(\Omega)^2)}
    \le C|v|^2.
\]
Subtracting the sensitivity system from the state difference system yields, for all $a,b,s\in H^1(\Omega)$,
\[
\begin{aligned}
    (\partial_t r_c,a)+M(\nabla r_\mu,\nabla a)&=0,\\
    (r_\mu,b)-\kappa_c(\nabla r_c,\nabla b)
    -(f_{cc}r_c+f_{c\phi}r_\phi,b)&=(\mathcal R_c,b),\\
    (\partial_t r_\phi,s)+L\kappa_\phi(\btheta)(\nabla r_\phi,\nabla s)
    +L(f_{\phi c}r_c+f_{\phi\phi}r_\phi,s)
    &=-L(\mathcal R_\phi,s)-L(\mathcal R_\kappa,\nabla s),
\end{aligned}
\]
with zero initial data. Let $r=(r_c,r_\phi)^{\mathsf T}$ and choose $\Lambda$ so that
\[
\begin{aligned}
 E_1={}&\tfrac12\bigl(\kappa_c\norm{\nabla r_c}_{L^2}^2
 +\kappa_\phi(\btheta)\norm{\nabla r_\phi}_{L^2}^2
 +(D^2_{(c,\phi)}f\,r,r)\\
 &\qquad+\Lambda\norm{r}_{L^2(\Omega)^2}^2\bigr)
 \simeq\norm{r}_{H^1(\Omega)^2}^2.
\end{aligned}
\]
Testing by $r_\mu$, $\partial_t r_c$, and $\partial_t r_\phi/L$, respectively, and adding the concentration and phase tests with $\Lambda r_c$ and $\Lambda r_\phi$ gives
\[
\begin{aligned}
 \frac{\dd E_1}{\dd t}
 +\gamma\bigl(\norm{\nabla r_\mu}_{L^2}^2+\norm{\partial_t r_\phi}_{L^2}^2\bigr)
 &\le a(t)E_1+C\bigl(\norm{\mathcal R_c}_{H^1}^2\\
 &\qquad
 +\norm{\mathcal R_\phi}_{L^2}^2+\norm{\mathcal R_\kappa}_{H^1}^2\bigr),
\end{aligned}
\]
where $a(t)=C(1+\norm{\partial_t c}_{L^2}+\norm{\partial_t\phi}_{L^2})\in L^1(0,T)$. 
Then $\dual{\partial_t r_c}{\mathcal R_c}=-M(\nabla r_\mu,\nabla\mathcal R_c)$, and integration by parts uses the zero normal trace of $\mathcal R_\kappa$. Gronwall's inequality yields $\norm{r}_{L^\infty(0,T;H^1(\Omega)^2)}\le C|v|^2$, proving \cref{eq:frechet_quadratic_remainder}.

For $i=1,2$, write $U_i=(c_i,\phi_i)$ and $Z_i^v=(z_i^v,\chi_i^v)$ for the state at $\btheta_i$ and its sensitivity in direction $v$, and set $\kappa_i=\kappa_\phi(\btheta_i)$ and $d_i=D\kappa_\phi(\btheta_i)v$.
Subtracting the sensitivity systems with the coefficients at $\btheta_1$ on the left gives zero initial data and the forcing terms
\[
\begin{aligned}
 \mathcal Q_\alpha={}&\bigl[D_{(U,\btheta)}f_\alpha(U_1;\btheta_1)-D_{(U,\btheta)}f_\alpha(U_2;\btheta_2)\bigr](Z_2^v,v),
 \quad \alpha\in\{c,\phi\},\\
 \mathcal Q_\kappa={}&(\kappa_1-\kappa_2)\nabla\chi_2^v
 +d_1\nabla(\phi_1-\phi_2)+(d_1-d_2)\nabla\phi_2.
\end{aligned}
\]
The strong state difference estimate, the sensitivity bounds, and $|d_1-d_2|\le C|\btheta_1-\btheta_2||v|$ yield
\[
 \norm{\mathcal Q_c}_{L^2(0,T;H^1)}
 +\norm{\mathcal Q_\phi}_{L^2(0,T;L^2)}
 +\norm{\mathcal Q_\kappa}_{L^2(0,T;H^1(\Omega)^2)}
 \le C|\btheta_1-\btheta_2||v|.
\]
Applying the preceding energy estimate implies
\[
\|(z_1^v-z_2^v,\chi_1^v-\chi_2^v)\|_
{L^\infty(0,T;H^1(\Omega)^2)}
\le C|\btheta_1-\btheta_2||v|.
\]
Since
$\F'(\btheta_i)v=(z_i^v(T),\chi_i^v(T))$,
taking the supremum over $|v|=1$ proves
\cref{eq:frechet_derivative_lipschitz}.

\end{proof}

\begin{proposition}[Decomposition of the joint sensitivity Gram matrix]
\label[proposition]{prop:component_gram}
Write $\F=(\F_c,\F_\phi)$ and $\Yobs=\mathcal Y_c\times\mathcal Y_\phi$, with the component inner products induced by the observation norm. For the canonical basis $\{e_i\}_{i=1}^p$ of $\R^p$, define
\[
\begin{gathered}
 (G_\alpha)_{ij}=(\F_\alpha'(\btheta^\dagger)e_i,
 \F_\alpha'(\btheta^\dagger)e_j)_{\mathcal Y_\alpha},
 \quad \alpha\in\{c,\phi\},\\
 G=\F'(\btheta^\dagger)^*\F'(\btheta^\dagger).
\end{gathered}
\]
Then
\[
\begin{gathered}
 G=G_c+G_\phi,\qquad
 v^{\mathsf T}Gv=\norm{\F_c'(\btheta^\dagger)v}_{\mathcal Y_c}^2
 +\norm{\F_\phi'(\btheta^\dagger)v}_{\mathcal Y_\phi}^2,\\
 \ker G=\ker\F_c'(\btheta^\dagger)\cap\ker\F_\phi'(\btheta^\dagger),\\
 \lambda_{\min}(G)\ge\lambda_{\min}(G_c)+\lambda_{\min}(G_\phi).
\end{gathered}
\]
\end{proposition}

\begin{proof}
For $v=\sum_{i=1}^p v_i e_i$ and $\alpha\in\{c,\phi\}$, the definition of $G_\alpha$ gives
\[
\begin{aligned}
 v^{\mathsf T}G_\alpha v
 &=\sum_{i,j=1}^p v_i v_j
   \bigl(\F_\alpha'(\btheta^\dagger)e_i,
         \F_\alpha'(\btheta^\dagger)e_j\bigr)_{\mathcal Y_\alpha}\\
 &=\norm{\F_\alpha'(\btheta^\dagger)v}_{\mathcal Y_\alpha}^2.
\end{aligned}
\]
The product observation inner product gives $G=G_c+G_\phi$. Both component terms are nonnegative, so
\[
\begin{aligned}
 v\in\ker G
 &\iff v^{\mathsf T}Gv=0\\
 &\iff \F_c'(\btheta^\dagger)v=0
        \quad\text{and}\quad\F_\phi'(\btheta^\dagger)v=0.
\end{aligned}
\]
This proves the kernel identity. Finally, the Rayleigh quotient gives
\[
 v^{\mathsf T}Gv
 \ge\bigl(\lambda_{\min}(G_c)+\lambda_{\min}(G_\phi)\bigr)|v|^2.
\]
Taking the minimum over $|v|=1$ proves the spectral bound.
\end{proof}

The terminal sensitivities belong to $H^1(\Omega)^2$, so their vanishing is independent of the choice between the $L^2$ and weighted $H^1$ norms. Thus the two Gram matrices are positive definite under the same kernel condition. The observation norm changes their eigenvalues and conditioning.

\begin{theorem}[Local Lipschitz stability]
\label{thm:gram_local}
Let \(G\) be the joint sensitivity Gram matrix in
\cref{prop:component_gram}. Suppose that $\F'(\btheta^\dagger)$ has full column rank, equivalently,
\[
\lambda_{\min}(G)>0.
\]
Then there exist $\rho>0$ and $C>0$, with $\overline{B_\rho(\btheta^\dagger)}\Subset U_\dagger$, such that, for all $\btheta_1,\btheta_2\in\overline{B_\rho(\btheta^\dagger)}$,
\begin{equation}
\label{eq:local_parameter_stability}
    |\btheta_1-\btheta_2|
    \le C\norm{\F(\btheta_1)-\F(\btheta_2)}_{\Yobs}.
\end{equation}
Moreover,
\begin{equation}
\label{eq:local_potential_stability}
    \norm{f(\cdot,\cdot;\btheta_1)-f(\cdot,\cdot;\btheta_2)}_{W^{1,\infty}(B_R)}
    \le C\norm{\F(\btheta_1)-\F(\btheta_2)}_{\Yobs}.
\end{equation}
For Inverse Problem II,
\begin{equation}
\label{eq:local_joint_stability}
\begin{aligned}
    &\norm{f(\cdot,\cdot;\btheta_1)-f(\cdot,\cdot;\btheta_2)}_{W^{1,\infty}(B_R)}
    +|\kappa_\phi(\btheta_1)-\kappa_\phi(\btheta_2)|\\
    &\qquad\le C\norm{\F(\btheta_1)-\F(\btheta_2)}_{\Yobs}.
\end{aligned}
\end{equation}
\end{theorem}
\begin{proof}
Set $\sigma=\sqrt{\lambda_{\min}(G)}>0$ and let $L_F$ be the constant in \cref{eq:frechet_derivative_lipschitz}. Choose $\rho>0$ such that
$\overline{B_\rho(\btheta^\dagger)}\Subset U_\dagger$ and $L_F\rho\le\sigma/2$.
For $v=\btheta_1-\btheta_2$ and $\eta(t)=\btheta_2+tv$, the segment lies in this ball and
\[
 \F(\btheta_1)-\F(\btheta_2)-\F'(\btheta^\dagger)v
 =\int_0^1[\F'(\eta(t))-\F'(\btheta^\dagger)]v\dd t.
\]
Since $\norm{\F'(\btheta^\dagger)v}_{\Yobs}\ge\sigma|v|$,
\[
\begin{aligned}
 \norm{\F(\btheta_1)-\F(\btheta_2)-\F'(\btheta^\dagger)v}_{\Yobs}
 &\le L_F\rho|v|,\\
 \norm{\F(\btheta_1)-\F(\btheta_2)}_{\Yobs}
 &\ge(\sigma-L_F\rho)|v|\ge\tfrac\sigma2|v|.
\end{aligned}
\]
This proves \cref{eq:local_parameter_stability} with $C=2/\sigma$.
For the potential, \cref{eq:admissible_potential} and the Cauchy--Schwarz inequality give
\[
\begin{aligned}
 &\norm{f(\cdot,\cdot;\btheta_1)-f(\cdot,\cdot;\btheta_2)}_{W^{1,\infty}(B_R)}\\
 &\quad\le
 \left(\sum_{\ell=1}^{p_b}
 \norm{\psi_\ell}_{W^{1,\infty}(B_R)}^2\right)^{1/2}|\btheta_1-\btheta_2|.
\end{aligned}
\]
Combining these bounds proves \cref{eq:local_potential_stability}. The estimate $|\kappa_\phi(\btheta_1)-\kappa_\phi(\btheta_2)|\le L_\kappa|\btheta_1-\btheta_2|$, with $L_\kappa$ the Lipschitz constant of $\kappa_\phi$, proves \cref{eq:local_joint_stability}.
\end{proof}

For each $t\in[0,T]$, define
$\F_t(\btheta)=(c_{\btheta}(t),\phi_{\btheta}(t))$,
where $\btheta\in U_\dagger$.

\begin{theorem}[Short-time positive definiteness of the joint sensitivity Gram matrix]
\label[theorem]{thm:initial-excitation}
Let $\btheta^\dagger$ and $U_\dagger$ be as in
\cref{thm:strong_solution_conditional}, with initial data independent
of $\btheta$. In particular,
$c_0,\phi_0\in D(A)$ and
$(c_0,\phi_0)(\overline\Omega)\Subset B_R$.
For $v\in\R^p$, set
\[
 q_v(c,\phi)=\sum_{\ell=1}^{p_b}v_\ell\psi_\ell(c,\phi),
 \qquad
 d_v=\nabla_{\btheta}\kappa_\phi(\btheta^\dagger)\cdot v,
\]
and define the initial response operator $B_0:\R^p\to L^2(\Omega)^2$ by
\begin{equation}
\label{eq:initial-excitation-operator}
 B_0v=
 \begin{pmatrix}
 M\Delta\bigl[\partial_c q_v(c_0,\phi_0)\bigr]\\[1mm]
 Ld_v\Delta\phi_0-L\partial_\phi q_v(c_0,\phi_0)
 \end{pmatrix}.
\end{equation}
Let $H_0=B_0^*B_0$, where the adjoint uses the
$L^2(\Omega)^2$ inner product, and denote the $L^2$ terminal Gram
matrix at $\btheta^\dagger$ by $G_t^{(0)}$. Then
\begin{equation}
\label{eq:initial-sensitivity-limit}
\begin{aligned}
 &\lim_{t\downarrow0}
 \norm{t^{-1}\F_t'(\btheta^\dagger)-B_0}
 _{\mathcal L(\R^p,L^2(\Omega)^2)}=0,\\
 &\lim_{t\downarrow0}\norm{t^{-2}G_t^{(0)}-H_0}_2=0.
\end{aligned}
\end{equation}
If $\lambda_0:=\lambda_{\min}(H_0)>0$, there exists
$t_*\in(0,T]$ such that, for every $0<t\le t_*$,
\begin{equation}
\label{eq:short-time-gram-lower-bound}
 \lambda_{\min}(G_t^{(0)})\ge\frac{\lambda_0}{4}t^2,
 \qquad
 \lambda_{\min}(G_t^{(H)})
 \ge\frac{\min\{w_c,w_\phi\}\lambda_0}{4}t^2,
\end{equation}
where $G_t^{(H)}$ is the Gram matrix for the weighted $H^1$
inner product in \cref{eq:H1_norm}. For each such fixed $t$,
\cref{eq:local_parameter_stability,eq:local_potential_stability,eq:local_joint_stability}
hold with $\F$ replaced by $\F_t$ on a parameter neighborhood that may depend on $t$.
\end{theorem}
\begin{proof}
All derivatives of $f$ below are evaluated along the solution
at $\btheta^\dagger$. Set $X=L^2(\Omega)^2$,
$Z_v=(z_v,\chi_v)$, and
\[
\mathcal A
=\operatorname{diag}
\bigl(M\kappa_c A^2,L\kappa_\phi(\btheta^\dagger)A\bigr).
\]
Eliminating $\xi_v$ from \cref{eq:continuous_sensitivity}
implies
\[
\partial_t Z_v+\mathcal A Z_v=g_v,
\qquad Z_v(0)=0,
\]
where
\[
g_v=
\begin{pmatrix}
-MA\bigl(f_{cc}z_v+f_{c\phi}\chi_v
+\partial_cq_v(c,\phi)\bigr)\\[1mm]
-L\bigl(f_{\phi c}z_v+f_{\phi\phi}\chi_v
+\partial_\phi q_v(c,\phi)+d_vA\phi\bigr)
\end{pmatrix}.
\]
By \cref{thm:strong_solution_conditional,thm:frechet_differentiability},
$c,\phi,z_v,\chi_v\in C([0,T];D(A))$. Then we have
\[
f_{cc}z_v+f_{c\phi}\chi_v
+\partial_cq_v(c,\phi)\in C([0,T];D(A)).
\]
Moreover, $A\phi\in C([0,T];L^2(\Omega))$,
so the second component of $g_v$ is continuous
in $L^2(\Omega)$. Hence $g_v\in C([0,T];X)$.
Using $z_v(0)=\chi_v(0)=0$, we obtain
\[
g_v(0)=
\begin{pmatrix}
-MA[\partial_cq_v(c_0,\phi_0)]\\[1mm]
-L\partial_\phi q_v(c_0,\phi_0)-Ld_vA\phi_0
\end{pmatrix}
=B_0v.
\]
Let $P_n$ be the Neumann spectral projections used in
\cref{thm:strong_solution_conditional}.
Set $b_{v,n}=P_nB_0v$ and $w_{v,n}(t)=Z_v(t)-tb_{v,n}$.
Then $b_{v,n}\in D(\mathcal A)=D(A^2)\times D(A)$ and
\[
\partial_t w_{v,n}+\mathcal A w_{v,n}
=g_v-b_{v,n}-t\mathcal A b_{v,n},
\qquad w_{v,n}(0)=0.
\]
Testing by $w_{v,n}$ and using the nonnegativity of
$\mathcal A$ yields
\[
\norm{w_{v,n}(t)}_X
\le\int_0^t
\norm{g_v(s)-b_{v,n}-s\mathcal A b_{v,n}}_X
\,\mathrm{d}s.
\]
Consequently,
\[
\begin{aligned}
\norm{t^{-1}Z_v(t)-B_0v}_X
\le {}&
\sup_{0\le s\le t}\norm{g_v(s)-g_v(0)}_X +2\norm{b_{v,n}-B_0v}_X
+\frac{t}{2}\norm{\mathcal A b_{v,n}}_X.
\end{aligned}
\]
Letting $t\downarrow0$ and then $n\to\infty$ gives
$t^{-1}\F_t'(\btheta^\dagger)v\to B_0v$ in $X$.
For the canonical basis $\{e_i\}_{i=1}^p$ of $\R^p$, set
$\eta(t)=
\norm{t^{-1}\F_t'(\btheta^\dagger)-B_0}_{\mathcal L(\R^p,X)}$.
Then
\[
\eta(t)^2
\le\sum_{i=1}^p
\norm{t^{-1}\F_t'(\btheta^\dagger)e_i-B_0e_i}_X^2
\longrightarrow0.
\]
The Gram matrices therefore satisfy
\[
\norm{t^{-2}G_t^{(0)}-H_0}_2
\le
\bigl(2\norm{B_0}_{\mathcal L(\R^p,X)}+\eta(t)\bigr)
\eta(t)
\longrightarrow0,
\]
proving \cref{eq:initial-sensitivity-limit}.
If $\lambda_0>0$, choose $t_*\in(0,T]$ such that
$\eta(t)\le\sqrt{\lambda_0}/2$ for $0<t\le t_*$.
For every $v\in\R^p$,
\[
\begin{aligned}
v^{\mathsf T}G_t^{(0)}v
&=\norm{\F_t'(\btheta^\dagger)v}_X^2\\
&\ge t^2\bigl(\sqrt{\lambda_0}-\eta(t)\bigr)^2|v|^2
\ge\frac{\lambda_0t^2}{4}|v|^2,\\
v^{\mathsf T}G_t^{(H)}v
&=\norm{\F_t'(\btheta^\dagger)v}_{\YH}^2
\ge\min\{w_c,w_\phi\}\,v^{\mathsf T}G_t^{(0)}v.
\end{aligned}
\]
Taking the minimum over $|v|=1$ proves
\cref{eq:short-time-gram-lower-bound}.
For each fixed $t\in(0,t_*]$, applying
\cref{thm:gram_local} to $\F_t$ implies the
local Lipschitz stability estimates on a parameter neighborhood
that may depend on $t$. The parameter estimate holds with
\[
C_t
=\frac{2}{
\displaystyle\min_{|v|=1}
\norm{\F_t'(\btheta^\dagger)v}_{\Yobs}}
\le\frac{4}{t\sqrt{m_Y\lambda_0}},
\]
where $m_Y=1$ for $\Yobs=X$ and
$m_Y=\min\{w_c,w_\phi\}$ for $\Yobs=\YH$.
\end{proof}

\begin{corollary}[Short-time local identifiability of polynomial potentials]
\label[corollary]{cor:polynomial-initial-excitation}
Under the hypotheses of \cref{thm:initial-excitation}, consider
Inverse Problem I with $p=5$ and
\[
 \psi_\ell(c,\phi)=\phi^{\ell-1}Q(c),
 \qquad Q(c)=(c-c_m)^2(c-c_p)^2,
 \qquad \ell=1,\ldots,5,
\]
as in \cref{eq:first_admissible_potential}.
Assume that $c_0$ is nonconstant and that there is a connected open
set $D\subset\Omega$ on which $Q(c_0)\ne0$ and $\phi_0$ is
nonconstant. Then $B_0$ is injective and $H_0$ is positive
definite. Consequently, \cref{eq:short-time-gram-lower-bound} holds
for this family for every sufficiently small positive terminal time.
\end{corollary}

\begin{proof}
For $v\in\R^5$, set $P_v(s)=\sum_{\ell=1}^5v_\ell s^{\ell-1}$.
Since $\kappa_\phi$ is fixed,
\[
 B_0v=
 \begin{pmatrix}
 M\Delta\bigl[P_v(\phi_0)Q'(c_0)\bigr]\\
 -LP_v'(\phi_0)Q(c_0)
 \end{pmatrix}.
\]
Suppose $B_0v=0$. 
$Q(c_0)\ne0$ on $D$ implies
$P_v'(\phi_0)=0$ throughout $D$.
As $\phi_0$ is continuous and nonconstant
on the connected set $D$, its range $\phi_0(D)$
contains a nondegenerate interval.
Thus $P_v'$ vanishes on an interval and
must be the zero polynomial.
Thus $P_v\equiv a$ for some constant $a$.
If $a\ne0$, the first component implies $\Delta Q'(c_0)=0$.
Moreover, $Q'(c_0)\in D(A)$ and
$\partial_nQ'(c_0)=Q''(c_0)\partial_nc_0=0$.
Testing its harmonic equation by $Q'(c_0)$ gives
$\nabla Q'(c_0)=0$. Since $\Omega$ is connected,
$Q'(c_0)$ is constant. This contradicts the interval of values taken by the continuous, nonconstant $c_0$, since the nonconstant polynomial $Q'$ cannot be constant on that interval.
Therefore $a=0$, so $P_v=0$ and $v=0$.
\end{proof}

\endgroup

\section{Numerical approximation and reconstruction analysis}
\label{sec:fem_discrete}
\begingroup
\setlength{\parskip}{2pt}
\setlength{\jot}{2pt}

We approximate the terminal observation map $\F$ by a semi-implicit mixed finite element scheme and its derivative $\F'$ by the corresponding discrete sensitivity map. Under the additional uniform regularity assumptions in \cref{thm:discrete_inverse_map_error} and the joint rank condition in \cref{thm:gram_local}, uniform approximation of $\F$ and $\F'$ yields a common discrete stability neighborhood and a reconstruction error bound. The analysis uses the Ritz projection and standard finite element estimates \cite{Grisvard1985,BrennerScott2008,Thomee2006}.

Let $\mathcal T_h$ be a shape regular, quasi-uniform triangulation of $\Omega$, with $h=\max_{K\in\mathcal T_h}\operatorname{diam}(K)$, and set $V_h=\{v_h\in C(\overline\Omega):v_h|_K\in P_1(K),\ K\in\mathcal T_h\}\subset H^1(\Omega)$.
Equip $\Y_h=V_h\times V_h$ with the inner product inherited from $\Yobs$.
Choose $N\in\mathbb N$ and set $\tau=T/N$, $t_n=n\tau$ for $n=0,\ldots,N$, and
$D_\tau u^n=(u^n-u^{n-1})/\tau$. Let $c_h^0,\phi_h^0\in V_h$ be prescribed approximations of
$c_0,\phi_0$.
For $n=1,\ldots,N$, find
$(c_h^n,\mu_h^n,\phi_h^n)\in V_h^3$ such that,
for all $v_h,w_h,s_h\in V_h$,
\begin{subequations}
\label{eq:discrete_forward_scheme}
\begin{empheq}[left=\empheqlbrace]{align}
(D_\tau c_h^n,v_h)
+M(\nabla\mu_h^n,\nabla v_h)&=0,\\
(\mu_h^n,w_h)
-\kappa_c(\nabla c_h^n,\nabla w_h)
-(\widehat f_c^R(c_h^{n-1},\phi_h^{n-1};\btheta),w_h)&=0,\\
(D_\tau\phi_h^n,s_h)
+L\kappa_\phi(\btheta)(\nabla\phi_h^n,\nabla s_h)
+L(\widehat f_\phi^R(c_h^{n-1},\phi_h^{n-1};\btheta),s_h)&=0.
\end{empheq}
\end{subequations}

Define the discrete terminal observation map by $F_{h,\tau}(\btheta)=(c_h^N(\btheta),\phi_h^N(\btheta))\in\Y_h$.
The approximation analysis uses
\begin{equation}
 \label{eq:cfl_condition}   
\tau\le C_{\rm CFL}h^2,
\qquad
\tau\le\tau_{\rm CFL},
\end{equation}
where $C_{\rm CFL}>0$ is fixed and $\tau_{\rm CFL}>0$ is sufficiently small, independently of $h$, $\tau$, and $\btheta$. 

Set $\varepsilon_{h,\tau}^{\rm disc}=h^2+\tau$ for $\Yobs=L^2(\Omega)^2$ and $\varepsilon_{h,\tau}^{\rm disc}=h+\tau$ for $\Yobs=\YH$.

\begin{theorem}[Uniform consistency of the discrete observation and sensitivity maps]
\label{thm:discrete_inverse_map_error}
For the canonical basis vectors $e_i\in\R^p$, write $(z_i,\xi_i,\chi_i)=(z_{e_i},\xi_{e_i},\chi_{e_i})$ for the solutions of \cref{eq:continuous_sensitivity}.
Assume that, uniformly for $\btheta\in\overline U_\dagger$, the forward and coordinate sensitivity solutions satisfy
\[
\begin{aligned}
    &c,\phi,z_i,\chi_i\in L^\infty(0,T;H^2(\Omega))
    \cap H^1(0,T;H^2(\Omega))\cap H^2(0,T;L^2(\Omega)),\\
    &\mu,\xi_i\in H^1(0,T;H^2(\Omega)),
    \qquad i=1,\ldots,p,
\end{aligned}
\]
with a common bound $C_{\rm reg}$. Let the discrete initial data be the corresponding mean preserving Ritz projections, and assume that \cref{eq:cfl_condition} holds. 
Then
\[
\begin{aligned}
    \sup_{\btheta\in\overline U_\dagger}
    \norm{F_{h,\tau}(\btheta)-\F(\btheta)}_{\Yobs}
    &\le C\varepsilon_{h,\tau}^{\rm disc},\\
    \sup_{\btheta\in\overline U_\dagger}
    \norm{F'_{h,\tau}(\btheta)-\F'(\btheta)}_{\mathcal L(\R^p,\Yobs)}
    &\le C\varepsilon_{h,\tau}^{\rm disc}.
\end{aligned}
\]
The discrete derivative in the coordinate direction $e_i$ is represented by $F'_{h,\tau}(\btheta)e_i=(z_{i,h}^N,\chi_{i,h}^N)$, $i=1,\ldots,p$.
\end{theorem}
\begin{proof}
The observation map and sensitivity map estimates are proved in \cref{app:state-consistency,app:sensitivity-consistency}.
\end{proof}

\begin{theorem}[Uniform discrete local Lipschitz stability]
\label[theorem]{cor:discrete-local-stability}
Under the assumptions of \cref{thm:discrete_inverse_map_error}, let $\btheta^\dagger\in U_\dagger$ satisfy the rank condition in \cref{thm:gram_local}. Define
\begin{equation}
\label{eq:discrete-gram-matrix}
    G_{h,\tau}(\btheta)
    =F'_{h,\tau}(\btheta)^*F'_{h,\tau}(\btheta),
    \qquad
    \bigl(G_{h,\tau}(\btheta)\bigr)_{ij}
    =\bigl(F'_{h,\tau}(\btheta)e_i,F'_{h,\tau}(\btheta)e_j\bigr)_{\Yobs}.
\end{equation}
Set $\lambda^\dagger=\lambda_{\min}(G)>0$ and $\sigma^\dagger=\sqrt{\lambda^\dagger}$.
There exist $\rho>0$, $\varepsilon_0>0$, and $C>0$, independent of $h$ and $\tau$, such that, whenever $\varepsilon_{h,\tau}^{\rm disc}\le\varepsilon_0$ and \cref{eq:cfl_condition} holds, $G_{h,\tau}(\btheta^\dagger)$ is positive definite and
\begin{equation}
\label{eq:uniform-discrete-local-stability}
    |\btheta_1-\btheta_2|
    \le C\norm{F_{h,\tau}(\btheta_1)-F_{h,\tau}(\btheta_2)}_{\Yobs},
    \quad \btheta_1,\btheta_2\in\overline{B_\rho(\btheta^\dagger)}.
\end{equation}
The constant $C$ and the radius $\rho$ are uniform for all such discretizations.
\end{theorem}

\begin{proof}
At $\btheta^\dagger$, write $D=\F'(\btheta^\dagger)$ and $D_{h,\tau}=F'_{h,\tau}(\btheta^\dagger)$. Uniform derivative consistency and boundedness give
\[
\begin{aligned}
 \norm{G_{h,\tau}(\btheta^\dagger)-G}_2
 &\le\bigl(\norm{D_{h,\tau}}+\norm D\bigr)
       \norm{D_{h,\tau}-D}\\
 &\le C_G\varepsilon_{h,\tau}^{\rm disc},
\end{aligned}
\]
where the derivative norms are in $\mathcal L(\R^p,\Yobs)$. Hence Weyl's inequality yields
\[
 \lambda_{\min}(G_{h,\tau}(\btheta^\dagger))
 \ge\lambda^\dagger-C_G\varepsilon_{h,\tau}^{\rm disc}
 \ge\lambda^\dagger/2
\]
when $C_G\varepsilon_0\le\lambda^\dagger/2$.
To obtain a common stability neighborhood, take $\btheta_1,\btheta_2\in\overline{B_\rho(\btheta^\dagger)}\Subset U_\dagger$, set $v=\btheta_1-\btheta_2$, and put $\eta(t)=\btheta_2+tv$. For every $t\in[0,1]$,
\[
\begin{aligned}
 \norm{F'_{h,\tau}(\eta(t))-D}
 &\le\norm{F'_{h,\tau}(\eta(t))-\F'(\eta(t))}
      +\norm{\F'(\eta(t))-D}\\
 &\le C_d\varepsilon_{h,\tau}^{\rm disc}+L_F\rho.
\end{aligned}
\]
Integration along the segment gives
\[
 F_{h,\tau}(\btheta_1)-F_{h,\tau}(\btheta_2)
 =Dv+\int_0^1\bigl[F'_{h,\tau}(\eta(t))-D\bigr]v\dd t.
\]
Since $\norm{Dv}_{\Yobs}\ge\sigma^\dagger|v|$, it follows that
\[
 \norm{F_{h,\tau}(\btheta_1)-F_{h,\tau}(\btheta_2)}_{\Yobs}
 \ge\bigl(\sigma^\dagger-C_d\varepsilon_{h,\tau}^{\rm disc}-L_F\rho\bigr)|v|.
\]
Choose $C_d\varepsilon_0\le\sigma^\dagger/4$ and $L_F\rho\le\sigma^\dagger/4$, in addition to the preceding Gram bound. Then \cref{eq:uniform-discrete-local-stability} holds with $C=2/\sigma^\dagger$, and both $C$ and $\rho$ are independent of $h$ and $\tau$.
\end{proof}

\begin{theorem}[Reconstruction error estimate]
\label{thm:reconstruction-error}
Let $\rho$ be given by \cref{cor:discrete-local-stability}, under the assumptions and discretization bounds of that theorem. Set $y=\F(\btheta^\dagger)$ and $K_\rho:=\overline{B_\rho(\btheta^\dagger)}\Subset U_\dagger$.
Suppose that the noisy data and their discrete representation satisfy $\norm{y^\delta-y}_{\Yobs}+\norm{y_h^\delta-y^\delta}_{\Yobs}\le\delta$.
For every $\btheta_{\rm rec}\in K_\rho$,
\[
 |\btheta_{\rm rec}-\btheta^\dagger|
 \le C\bigl(\norm{F_{h,\tau}(\btheta_{\rm rec})-y_h^\delta}_{\Yobs}
 +\delta+\varepsilon_{h,\tau}^{\rm disc}\bigr).
\]
For $\varepsilon_{\rm opt}\ge0$, let
$\widetilde{\btheta}_{h,\tau}^\delta\in K_\rho$
be an approximate discrete solution satisfying
\[
    \norm{
        F_{h,\tau}(\widetilde{\btheta}_{h,\tau}^\delta)
        -y_h^\delta
    }_{\Yobs}
    \le
    \inf_{\btheta\in K_\rho}
    \norm{F_{h,\tau}(\btheta)-y_h^\delta}_{\Yobs}
    +\varepsilon_{\rm opt}.
\]
The quantity $\varepsilon_{\rm opt}$ denotes the residual minimization error.
Then
\[
    \left|
        \widetilde{\btheta}_{h,\tau}^\delta
        -\btheta^\dagger
    \right| \le C\bigl(
        \delta+\varepsilon_{h,\tau}^{\rm disc}+\varepsilon_{\rm opt}
    \bigr).
\]
Both bounds also hold for the potential error in $W^{1,\infty}(B_R)$, together with the error in $\kappa_\phi$ for Inverse Problem II.
\end{theorem}

\begin{proof}
By \cref{eq:uniform-discrete-local-stability}, for
$\btheta_{\rm rec}\in K_\rho$,
\[
\begin{aligned}
|\btheta_{\rm rec}-\btheta^\dagger| \le C
\norm{F_{h,\tau}(\btheta_{\rm rec})
-F_{h,\tau}(\btheta^\dagger)}_{\Yobs} 
\le C\Bigl(
\norm{F_{h,\tau}(\btheta_{\rm rec})
-y_h^\delta}_{\Yobs} +
\norm{F_{h,\tau}(\btheta^\dagger)
-y_h^\delta}_{\Yobs}
\Bigr),
\end{aligned}
\]
and
\[
\begin{aligned}
&\norm{F_{h,\tau}(\btheta^\dagger)
-y_h^\delta}_{\Yobs} \le
\norm{F_{h,\tau}(\btheta^\dagger)
-\F(\btheta^\dagger)}_{\Yobs}
+\norm{y-y^\delta}_{\Yobs}
+\norm{y^\delta-y_h^\delta}_{\Yobs} \le C\varepsilon_{h,\tau}^{\rm disc}+\delta.
\end{aligned}
\]
This proves the first estimate.
Since $\btheta^\dagger\in K_\rho$, 
\[
\begin{aligned}
&\norm{
F_{h,\tau}(\widetilde{\btheta}_{h,\tau}^\delta)
-y_h^\delta}_{\Yobs} \le
\norm{F_{h,\tau}(\btheta^\dagger)
-y_h^\delta}_{\Yobs}
+\varepsilon_{\rm opt} \le
C\varepsilon_{h,\tau}^{\rm disc}
+\delta+\varepsilon_{\rm opt}.
\end{aligned}
\]
Applying the first estimate with
$\btheta_{\rm rec}
=\widetilde{\btheta}_{h,\tau}^\delta$
yields
\[
|\widetilde{\btheta}_{h,\tau}^\delta
-\btheta^\dagger|
\le C\bigl(
\delta+\varepsilon_{h,\tau}^{\rm disc}
+\varepsilon_{\rm opt}\bigr).
\]
The potential error estimate follows from
\cref{eq:admissible_potential}, while the estimate
for $\kappa_\phi$ follows from its Lipschitz
continuity with respect to $\btheta$.
\end{proof}

The differentiability of the discrete observation map allow both inverse problems to be solved by sensitivity-based Levenberg--Marquardt (LM) methods \cite{Kaltenbacher2008,NocedalWright2006,More1978}. The two algorithms use the same discrete sensitivity equations but differ in the residual weighting and damping strategy. For Inverse Problem I, an Armijo line search is combined with a concentration-normalized \(L^2\) objective. For Inverse Problem II, parameter scaling and diagonal damping are used to account for the different magnitudes of the chemical and gradient energy coefficients, while the weighted \(H^1\) objective includes gradient information from the terminal fields.

We apply the scaled LM methods in Algorithms~\ref{alg:inverse-I} and~\ref{alg:inverse-II} with $\btheta=S q$, $S=\operatorname{diag}(s_1,\ldots,s_p)$, $s_i>0$, and $\mathcal Q=S^{-1}\Pad$.
For the nodal basis $\{\varphi_a\}_{a=1}^{n_h}$ of $V_h$, let
$(M_h)_{ab}=(\varphi_b,\varphi_a)$ and $(K_h)_{ab}=(\nabla\varphi_b,\nabla\varphi_a)$, and set
\[
 W_0=\operatorname{diag}(M_h,M_h),\qquad
 W_H=\operatorname{diag}\bigl(w_cM_h+w_{\nabla c}K_h,\,
 w_\phi M_h+w_{\nabla\phi}K_h\bigr).
\]
With $(W^{1/2})^{\mathsf T}W^{1/2}=W$, define in nodal coordinates
\[
\begin{aligned}
 \mathcal R_{h,\tau}(q)&=W^{1/2}\bigl(F_{h,\tau}(S q)-y_h^\delta\bigr),\\
 j(q)&=\tfrac12\|\mathcal R_{h,\tau}(q)\|_2^2,
 \qquad J_{\rm opt}(q)=D_q\mathcal R_{h,\tau}(q).
\end{aligned}
\]
At $\btheta=S q$, the discrete sensitivities
$(z_{i,h}^n,\xi_{i,h}^n,\chi_{i,h}^n)=\partial_{\theta_i}(c_h^n,\mu_h^n,\phi_h^n)$
are obtained by differentiating \cref{eq:discrete_forward_scheme}, with $z_{i,h}^0=\chi_{i,h}^0=0$.
The columns of $J_{\rm opt}$ are
\begin{equation}
\label{eq:sensitivity_jacobian_column}
 J_{{\rm opt},i}(q)=s_iW^{1/2}(z_{i,h}^N,\chi_{i,h}^N).
\end{equation}
Damping updates are clipped to $[\lambda_{\min},\lambda_{\max}]$ with the settings in \cref{tab:algorithm_parameters}.

\begin{table}[b]
\centering
\caption{Parameters for the scaled LM reconstruction.}
\label{tab:algorithm_parameters}
\setlength{\tabcolsep}{5pt}
\begin{adjustbox}{max width=\linewidth}
\begin{tabular}{@{}lcc@{}}
\toprule
Parameter & Example 1 & Example 2\\
\midrule
Armijo parameter $\sigma$ & $10^{-4}$ & --\\
Scaling matrix $S$ & $I_5$ & $\operatorname{diag}(1,1,50,0.01)$\\
Damping $(\lambda_0,\lambda_{\min},\lambda_{\max})$ & $(10^{-4},10^{-10},10^6)$ & $(10^{-3},10^{-12},10^{12})$\\
Rejection factor $\gamma_{\rm rej}$ & $10$ & $10$\\
Damping reduction factor $\gamma_{\rm dec}$ & $0.7$ & $0.3$\\
Trial limit & $\ell_{\max}+1=8$ & $n_{\rm LM}=8$\\
Additional parameters & $\alpha_0=1,\ \beta_{\rm bt}=0.5$ & $\eta_{\rm lo}=0.25,\ \eta_{\rm hi}=0.75,\ \gamma_{\rm inc}=2$\\
Stopping tolerances & $\varepsilon_{\rm obj}=10^{-8}$ & $\varepsilon_j=10^{-10},\ \varepsilon_q=10^{-5}$\\
\bottomrule
\end{tabular}
\end{adjustbox}
\end{table}

\begin{algorithm}[H]
\caption{Armijo--Levenberg--Marquardt reconstruction for Inverse Problem I}
\label{alg:inverse-I}
\KwIn{$y_h^\delta=(c_T^\delta,\phi_T^\delta)$, phase concentrations $c_m<c_p$, $q^0\in\mathcal Q$, $\varepsilon_{\rm obj}$, $k_{\max}$, and the parameters in \cref{tab:algorithm_parameters}.}
\KwOut{Reconstructed parameter $\btheta_{\rm rec}$ and terminal fields.}
Set $q=q^0$, $\lambda=\lambda_0$, and $W=W_{\rm I}=|\Omega|^{-1}\operatorname{diag}((c_p-c_m)^{-2}M_h,M_h)$\;
Define $j(q)=\tfrac{1}{2|\Omega|}
 \bigl(\|\tfrac{c_h^N(Sq)-c_T^\delta}{c_p-c_m}\|_{L^2(\Omega)}^2
 +\|\phi_h^N(Sq)-\phi_T^\delta\|_{L^2(\Omega)}^2\bigr)$\;
Use the Armijo test $j(q+\alpha d)\le j(q)-\sigma\alpha\,
 d^{\mathsf T}\bigl(J_{\rm opt}(q)^{\mathsf T}J_{\rm opt}(q)+\lambda I\bigr)d$\;
\For{$k=0,\ldots,k_{\max}-1$}{
    Solve \cref{eq:discrete_forward_scheme} at $Sq$ and evaluate
    $r_k=\mathcal R_{h,\tau}(q)$ and $j_k=j(q)$\;
    \lIf{$\sqrt{j_k}\le\varepsilon_{\rm obj}$}{\textbf{stop}}
    Assemble $J_k=J_{\rm opt}(q)$ from \cref{eq:sensitivity_jacobian_column}\;
    \Repeat{an Armijo step is accepted}{
        Solve $(J_k^{\mathsf T}J_k+\lambda I)d=-J_k^{\mathsf T}r_k$\;
        \lIf{$d=0$}{\textbf{stop}}
        Test $\alpha=\alpha_0\beta_{\rm bt}^{\ell}$, $\ell=0,\ldots,\ell_{\max}$,
        and accept the first $q+\alpha d\in\mathcal Q$ satisfying the Armijo test\;
        \lIf{no step is accepted}{\textbf{stop} if $\lambda=\lambda_{\max}$, otherwise set $\lambda\gets\gamma_{\rm rej}\lambda$}
    }
    Set $q\gets q+\alpha d$ and $\lambda\gets\gamma_{\rm dec}\lambda$\;
}
\Return{$\btheta_{\rm rec}=Sq$ and the corresponding terminal fields}\;
\end{algorithm}

\begin{algorithm}[H]
\caption{Levenberg--Marquardt reconstruction for Inverse Problem II}
\label{alg:inverse-II}
\KwIn{Terminal observation $y_h^\delta$, $q^0\in\mathcal Q$, $\varepsilon_j$, $\varepsilon_q$, $k_{\max}$, and the damping parameters.}
\KwOut{Reconstructed parameter $\btheta_{\rm rec}$ and terminal fields.}
Set $q=q^0$, $W=W_H$, and $\lambda=\lambda_0$\;
\For{$k=0,\ldots,k_{\max}-1$}{
    Evaluate $r_k=\mathcal R_{h,\tau}(q)$, $j_k=j(q)$, $J_k=J_{\rm opt}(q)$,
    and $g_k=J_k^{\mathsf T}r_k$\;
    Set $D_k=\operatorname{diag}\bigl(
      \max\{|(J_k^{\mathsf T}J_k)_{ii}|,10^{-10}\}
      \bigr)_{i=1}^p$\;
    \For{$m=0,\ldots,n_{\rm LM}-1$}{
        Solve $(J_k^{\mathsf T}J_k+\lambda D_k)d=-g_k$\;
        \lIf{$d=0$}{\textbf{stop}}
        Set $q_{\rm tr}=q+d$ and evaluate $j_{\rm tr}=j(q_{\rm tr})$ only if $q_{\rm tr}\in\mathcal Q$\;
        \If{$q_{\rm tr}\in\mathcal Q$ and $j_{\rm tr}<j_k$}{
            Compute $\varrho_k=(j_k-j_{\rm tr})/
              \bigl(-g_k^{\mathsf T}d-\tfrac12\|J_kd\|_2^2\bigr)$\;
Accept $q\gets q_{\rm tr}$. Multiply $\lambda$ by $\gamma_{\rm dec}$ if $\varrho_k>\eta_{\rm hi}$ or by $\gamma_{\rm inc}$ if $\varrho_k<\eta_{\rm lo}$. Otherwise, leave $\lambda$ unchanged\;
            \Break\;
        }
        Set $\lambda\gets\gamma_{\rm rej}\lambda$\;
    }
    \lIf{no trial is accepted}{\textbf{stop}}
    \lIf{$\dfrac{|j_{\rm tr}-j_k|}{1+|j_k|}\le\varepsilon_j$
    and $\|d\|_2\le\varepsilon_q$}{\textbf{stop}}
}
\Return{$\btheta_{\rm rec}=Sq$ and the corresponding terminal fields}\;
\end{algorithm}

\endgroup

\section{Numerical examples}
\label{sec:numerics}

All parameter values in this section are given in normalized units. The computations use $f$, with $B_R$ chosen to contain the bounded range of $(c_h^n,\phi_h^n)$ so that $f=\widehat f^R$ along the discrete trajectories.
The examples both use the single terminal observation $y^\delta=(c^\delta(T),\phi^\delta(T))$.
The computational domain is $\Omega=(0,100)^2$, with $n_x=n_y=101$ nodes in each coordinate direction, time step $\tau=0.01$, and final time $T=10$.

For noisy data, $y_h^\delta=y_h+\zeta_h^\delta$, with $y_h=(c_T,\phi_T)$ and $\zeta_h^\delta=(\zeta_{c,h}^\delta,\zeta_{\phi,h}^\delta)$. The tables use $\delta_h=\|\zeta_h^\delta\|_{\Yobs}$, ${\rm RMSE}(e_h)=\|e_h\|_{L^2}/\sqrt{|\Omega|}$, and the relative parameter error $|\btheta_{\rm rec}-\btheta^\dagger|/|\btheta^\dagger|$.

\subsection{Concrete potentials used in the numerical examples}
\label{subsec:numerical_potentials}
We use the following two potential families.
The first example examines the recovery of a phase dependent polynomial potential, whereas the second considers joint identification of chemical and gradient energy coefficients in a phase interpolated potential.

\begin{enumerate}
\def\labelenumi{\arabic{enumi}.}
\item
First admissible class.
The potential is given by
\begin{equation}
\label{eq:first_admissible_potential}
    f^{(1)}(c,\phi;\btheta)
    =f_0^{(1)}(c,\phi)+\sum_{j=0}^4 \theta_{j+1}\psi_j^{(1)}(c,\phi),
\end{equation}
where
\begin{equation*}
    f_0^{(1)}(c,\phi)=\beta\phi^2(1-\phi)^2,
    \qquad
    \psi_j^{(1)}(c,\phi)=\phi^jQ(c),
    \qquad
    Q(c)=(c-c_m)^2(c-c_p)^2.
\end{equation*}
This class of potentials contains five parameters. Set
\[
    \bm m=(m_0,m_1,m_2,m_3,m_4)^{\mathsf T},
    \qquad m_j=\theta_{j+1}.
\]
We identify $\btheta$ with $\bm m$ in the first class.
\begin{equation}
\label{eq:numerical_fm}
    f_m(c,\phi)=f^{(1)}(c,\phi;\bm m),
   \qquad \bm m\in\Pad\subset\R^5.
\end{equation}
The first potential class combines a prescribed phase-field double-well potential with a phase-dependent contribution to the concentration energy. The double-well term favors the two pure phase states, while \(Q(c)\) vanishes at the reference matrix and precipitate concentrations. The polynomial coefficients determine how the concentration-dependent contribution varies with the local phase state. Through its derivatives with respect to \(c\) and \(\phi\), this contribution couples solute redistribution with phase evolution. This five-parameter class is used to examine the recovery of coupled polynomial potential coefficients.

\item
Second admissible class.
The potential is given by
\begin{equation}
\label{eq:second_admissible_potential}
    f^{(2)}(c,\phi;\btheta)
    =\theta_1\psi_1^{(2)}(c,\phi)+\theta_2\psi_2^{(2)}(c,\phi)+\theta_3\psi_3^{(2)}(c,\phi),
\end{equation}
where
\begin{equation*}
    \psi_1^{(2)}(c,\phi)=(1-h(\phi))(c-c_m)^2,
    \qquad
    \psi_2^{(2)}(c,\phi)=h(\phi)(c-c_p)^2,
    \qquad
    \psi_3^{(2)}(c,\phi)=g(\phi).
\end{equation*}
\begin{equation*}
    h(\phi)=\phi^2(3-2\phi),
    \qquad
    g(\phi)=\phi^2(1-\phi)^2.
\end{equation*}
In this second class, the phase gradient coefficient $\kappa_\phi$
is also included among the unknown energetic coefficients, so that
\[
    \kappa_\phi(\btheta)=\theta_4.
\]
Set
\[
    \bmeta=(A,B,C,\kappa_\phi)^{\mathsf T},
    \qquad A=\theta_1,\quad B=\theta_2,\quad C=\theta_3,\quad \kappa_\phi=\theta_4.
\]
We identify $\btheta$ with $\bmeta$ in the second class.
\begin{equation}
\label{eq:numerical_feta}
    f_\eta(c,\phi)=f^{(2)}(c,\phi;\bmeta),
    \qquad \bmeta\in\Pad\subset\R^4.
\end{equation}
The second potential class interpolates between two quadratic chemical energy wells associated with the matrix and precipitate phases. The coefficients \(A\) and \(B\) determine the curvatures of the respective wells, while \(C\) controls the phase-field double-well barrier. The gradient energy coefficient \(\kappa_\phi\) influences the diffuse interface width and interfacial energy. We jointly recover these four parameters using a weighted \(H^1\) objective that incorporates both terminal field values and their spatial gradients.

\end{enumerate}

\subsection{Example 1}
\label{subsec:numerics_m_noiseless}

Example 1 reconstructs the coefficient vector $\bm m=(m_0,\ldots,m_4)^{\mathsf T}$ for the class $f^{(1)}$, using the notation $f_m$ in \cref{eq:numerical_fm}. Set $M=1, L=1, \kappa_c=1, \kappa_\phi=0.1, \beta=0.5, c_m=0.16, c_p=0.229$.
The reference potential is
\[
 f_m^\dagger(c,\phi)=\phi^2(1-\phi)^2
       \bigl[2(c-0.16)^2(c-0.229)^2+0.5\bigr].
\]
The initial fields are fixed smooth perturbations of constant states,
\[
\begin{aligned}
 c_0&=0.195+\omega_c, & \omega_c&=0.070\cos(2\pi x/100)\cos(2\pi y/100)+0.045\cos(4\pi x/100),\\
 \phi_0&=\tfrac12+\omega_\phi, & \omega_\phi&=0.35\cos(2\pi x/100)+0.10\cos(2\pi y/100).
\end{aligned}
\]
The corresponding noisy case uses the same parameters and prescribed initial fields.
These initial fields satisfy the conditions of
\cref{cor:polynomial-initial-excitation}, since
$c_0$ is nonconstant and there exists a connected
open subset of $\Omega$ on which $Q(c_0)>0$
and $\phi_0$ is nonconstant.

\begin{figure}[p]
    \centering
    \includegraphics[width=0.65\linewidth]{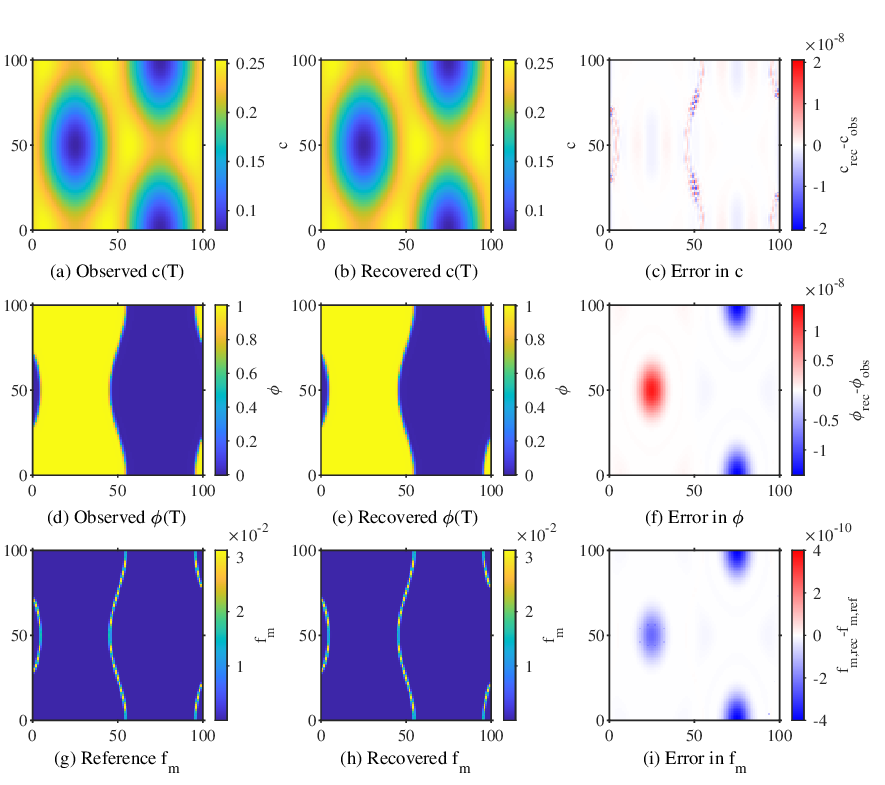}
    \caption{Example 1 with noiseless terminal data. Panels (a,d) show the observed $c$ and $\phi$, (b,e) the reconstructed terminal fields, (c,f) the data residuals, (g) the reference terminal potential density field $f_{m,h}^{\rm ref}$, (h) the reconstructed terminal potential density field $f_{m,h}^{\rm rec}$, and (i) their difference.}
    \label{fig:m_noiseless_1}
\end{figure}

\paragraph{Noiseless case.}
\Cref{fig:m_noiseless_1} shows the terminal fields and the reconstructed terminal potential density field. Let $I_h$ denote nodal interpolation onto $V_h$. The terminal potential density fields used in both examples are$
 f_h^{\rm rec}=I_hf(c_h^N,\phi_h^N;\btheta_{\rm rec}),$ $ f_h^{\rm ref}=I_hf(c_T^\delta,\phi_T^\delta;\btheta^\dagger).$

\paragraph{Noisy data.}
\label{subsec:numerics_m_noise}

\begin{figure}[p]
    \centering
    \includegraphics[width=0.65\linewidth]{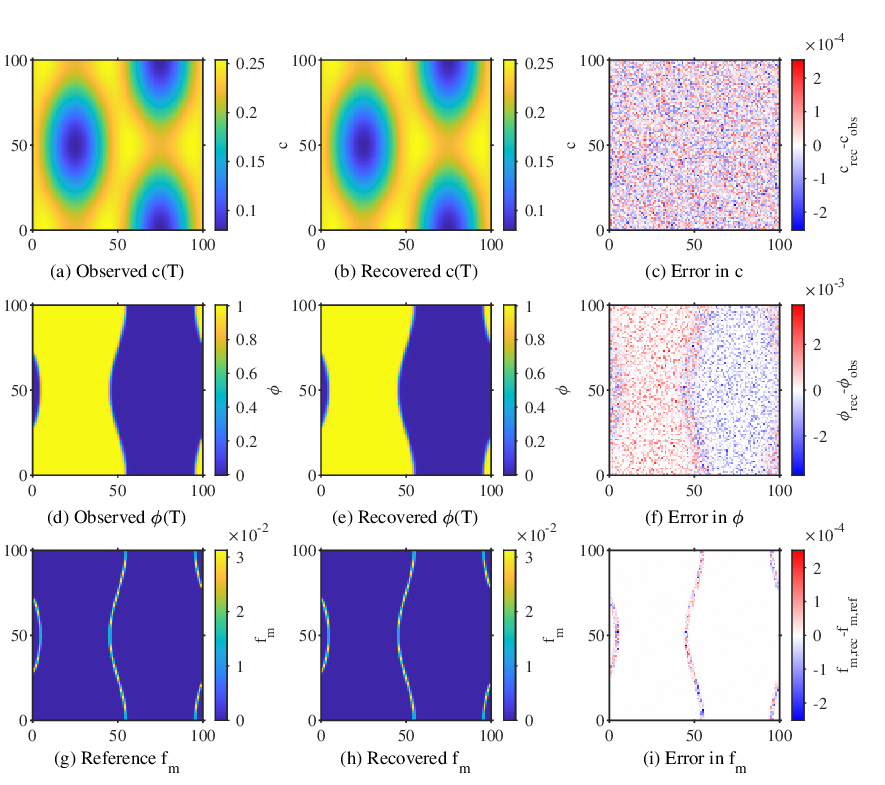}
    \caption{Example 1 with noisy terminal data. Panels (a,d) show the observed $c$ and $\phi$, (b,e) the reconstructed terminal fields, (c,f) the data residuals, (g) the reference terminal potential density field $f_{m,h}^{\rm ref}$, (h) the reconstructed terminal potential density field $f_{m,h}^{\rm rec}$, and (i) their difference.}
    \label{fig:m_noise_1}
\end{figure}

Gaussian perturbations are added to $c(T)$ and $\phi(T)$, with ${\rm RMSE}(\zeta_{c,h}^\delta)=4.905\times10^{-5}$ and ${\rm RMSE}(\zeta_{\phi,h}^\delta)=5.703\times10^{-4}$. The noise level is $\delta_h^{(m)}=5.724\times10^{-2}$, with $\delta_h^{(m)}/|\Omega|^{1/2}=5.724\times10^{-4}$.
\Cref{fig:m_noise_1} shows the noisy observations, the reconstructed terminal fields, and the terminal potential density field difference. The terminal residuals and potential density field errors are reported in \cref{tab:m_field_errors}.

\begingroup
\setlength{\floatsep}{6pt plus 2pt minus 1pt}
\setlength{\textfloatsep}{10pt plus 2pt minus 2pt}
\begin{table}[htbp]
\footnotesize
\centering
\renewcommand{\arraystretch}{0.92}
\setlength{\aboverulesep}{0.2ex}
\setlength{\belowrulesep}{0.3ex}
\captionsetup{skip=2pt}
\caption{Terminal errors for Example 1. Relative $L^2$ denominators are observation norms for residuals, unperturbed state norms for noise, and $\|f_h^{\rm ref}\|_{L^2}$ for field differences, also in \cref{tab:eta_field_errors}.}
\label{tab:m_field_errors}
\setlength{\tabcolsep}{3pt}
\begin{adjustbox}{max width=\linewidth}
\begin{tabular}{@{}llcccc@{}}
\toprule
Type & Object & RMSE & $L^2$ norm & Relative $L^2$ & $L^\infty$ norm\\
\midrule
\multicolumn{6}{@{}l}{Noiseless}\\
Residual & $c_h^N-c_T$ & $7.241\times10^{-10}$ & $7.241\times10^{-8}$ & $3.609\times10^{-9}$ & $2.055\times10^{-8}$\\
Residual & $\phi_h^N-\phi_T$ & $2.307\times10^{-9}$ & $2.307\times10^{-7}$ & $3.290\times10^{-9}$ & $1.428\times10^{-8}$\\
Residual & $(c_h^N,\phi_h^N)-(c_T,\phi_T)$ & $2.418\times10^{-9}$ & $2.418\times10^{-7}$ & $3.315\times10^{-9}$ & $2.056\times10^{-8}$\\
Potential density field & $f_{m,h}^{\rm rec}-f_{m,h}^{\rm ref}$ & $5.576\times10^{-11}$ & $5.576\times10^{-9}$ & $1.917\times10^{-8}$ & $4.003\times10^{-10}$\\
\midrule
\multicolumn{6}{@{}l}{Noisy}\\
Noise & $\zeta_{c,h}^\delta$ & $4.905\times10^{-5}$ & $4.905\times10^{-3}$ & $2.445\times10^{-4}$ & $2.524\times10^{-4}$\\
Noise & $\zeta_{\phi,h}^\delta$ & $5.703\times10^{-4}$ & $5.703\times10^{-2}$ & $8.135\times10^{-4}$ & $3.719\times10^{-3}$\\
Noise & $\zeta_h^\delta$ & $5.724\times10^{-4}$ & $5.724\times10^{-2}$ & $7.849\times10^{-4}$ & $3.719\times10^{-3}$\\
Residual & $c_h^N-c_T^\delta$ & $4.904\times10^{-5}$ & $4.904\times10^{-3}$ & $2.444\times10^{-4}$ & $2.541\times10^{-4}$\\
Residual & $\phi_h^N-\phi_T^\delta$ & $5.701\times10^{-4}$ & $5.701\times10^{-2}$ & $8.134\times10^{-4}$ & $3.718\times10^{-3}$\\
Residual & $(c_h^N,\phi_h^N)-(c_T^\delta,\phi_T^\delta)$ & $5.722\times10^{-4}$ & $5.722\times10^{-2}$ & $7.849\times10^{-4}$ & $3.719\times10^{-3}$\\
Potential density field & $f_{m,h}^{\rm rec}-f_{m,h}^{\rm ref}$ & $1.128\times10^{-5}$ & $1.128\times10^{-3}$ & $3.876\times10^{-3}$ & $2.515\times10^{-4}$\\
\bottomrule
\end{tabular}
\end{adjustbox}
\end{table}

\begin{table}[htbp]
\footnotesize
\centering
\captionsetup{skip=4pt}
\caption{Reconstruction results for $\bm m$ in Example 1. $\mathrm{RMSE}_{\bm m}=|\bm m-\bm m^\dagger|/\sqrt{5}$.}
\label{tab:m_param_errors}
\setlength{\tabcolsep}{2pt}
\begin{adjustbox}{max width=\linewidth}
\begin{tabular}{@{}clccccc@{}}
\toprule
Data & Parameter & True value & Initial value & Recovered value & Absolute error & Relative error\\
\midrule
Noiseless & $m_0$ & $0$ & $0.80$ & $-2.819\times10^{-6}$ & $2.819\times10^{-6}$ & --\\
Noiseless & $m_1$ & $0$ & $-1.20$ & $1.012\times10^{-4}$ & $1.012\times10^{-4}$ & --\\
Noiseless & $m_2$ & $2$ & $0.40$ & $2.000$ & $4.000\times10^{-4}$ & $2.000\times10^{-4}$\\
Noiseless & $m_3$ & $-4$ & $-0.80$ & $-3.999$ & $5.900\times10^{-4}$ & $1.475\times10^{-4}$\\
Noiseless & $m_4$ & $2$ & $0.30$ & $2.000$ & $2.900\times10^{-4}$ & $1.450\times10^{-4}$\\
\midrule
Noisy & $m_0$ & $0$ & $0.80$ & $-2.430\times10^{-3}$ & $2.430\times10^{-3}$ & --\\
Noisy & $m_1$ & $0$ & $-1.20$ & $-2.576\times10^{-2}$ & $2.576\times10^{-2}$ & --\\
Noisy & $m_2$ & $2$ & $0.40$ & $2.105$ & $1.052\times10^{-1}$ & $5.259\times10^{-2}$\\
Noisy & $m_3$ & $-4$ & $-0.80$ & $-4.166$ & $1.656\times10^{-1}$ & $4.140\times10^{-2}$\\
Noisy & $m_4$ & $2$ & $0.30$ & $2.089$ & $8.851\times10^{-2}$ & $4.426\times10^{-2}$\\
\midrule
Noiseless & $\mathrm{RMSE}_{\bm m}$ & \multicolumn{5}{c}{$3.471\times10^{-4}$, relative parameter error $1.584\times10^{-4}$}\\
Noisy & $\mathrm{RMSE}_{\bm m}$ & \multicolumn{5}{c}{$9.694\times10^{-2}$, relative parameter error $4.425\times10^{-2}$}\\
\bottomrule
\end{tabular}
\end{adjustbox}
\end{table}

For noiseless data, the relative parameter error is $1.584\times10^{-4}$ and the joint terminal $L^2$ residual is $2.418\times10^{-7}$. The nonzero coefficients have componentwise relative errors at most $2.0\times10^{-4}$, as shown in \cref{tab:m_param_errors}. For noisy data, the terminal residual reaches the prescribed noise level in \cref{tab:m_field_errors}.

\FloatBarrier
\subsection{Example 2}
\label{subsec:numerics_eta_noiseless}
\setlength{\parskip}{2pt}
\setlength{\jot}{2pt}
Example 2 reconstructs the coefficients of the class $f^{(2)}$ and the phase gradient coefficient, using $f_\eta$ in \cref{eq:numerical_feta}. Set $M=1, L=1, \kappa_c=0.1, c_m=0.16, c_p=0.229$.
The reconstruction uses the weighted $H^1$ observation norm in \cref{eq:H1_norm}, with
$w_c=1$, $w_\phi=5$, $w_{\nabla c}=0.05$, and $w_{\nabla\phi}=0.5$.

The reference potential is
\[
 f_\eta^\dagger(c,\phi)=(1-h(\phi))(c-0.16)^2
   +h(\phi)(c-0.229)^2+50\phi^2(1-\phi)^2.
\]
The initial fields for Example~2 are fixed smooth perturbations of constant states,
\[
\begin{aligned}
 c_0&=\tfrac12(c_m+c_p)+\omega_c,\qquad \phi_0=\tfrac12+\omega_\phi,\\
 \omega_c&=\omega_\phi=0.05\cos(3\pi x/100)\cos(3\pi y/100).
\end{aligned}
\]
Let
$B_{0,c}$ and $B_{0,\phi}$ denote the concentration
and phase components of the initial response operator
$B_0$ in \cref{eq:initial-excitation-operator}.
Direct substitution and comparison of polynomial
coefficients yield
\[
\ker B_{0,c}=\operatorname{span}\{e_3,e_4\},
\qquad
\ker B_{0,\phi}
=\operatorname{span}
\{(1,1,-3(c_p-c_m),0)^{\mathsf T}\},
\]
in the physical parameter coordinates
$(A,B,C,\kappa_\phi)$.
Thus neither component of the initial response is
injective, whereas their combination is injective,
since $\ker B_0
=\ker B_{0,c}\cap\ker B_{0,\phi}
=\{0\}.$

\begingroup
\setlength{\intextsep}{0pt}
\setlength{\parskip}{0pt}
\captionsetup[figure]{skip=2pt}
\paragraph{Noiseless case.}
\Cref{fig:eta_noiseless_1} shows the reconstructed terminal fields and terminal potential density field.

\begin{figure}[H]
    \centering
    \includegraphics[width=0.63\linewidth]{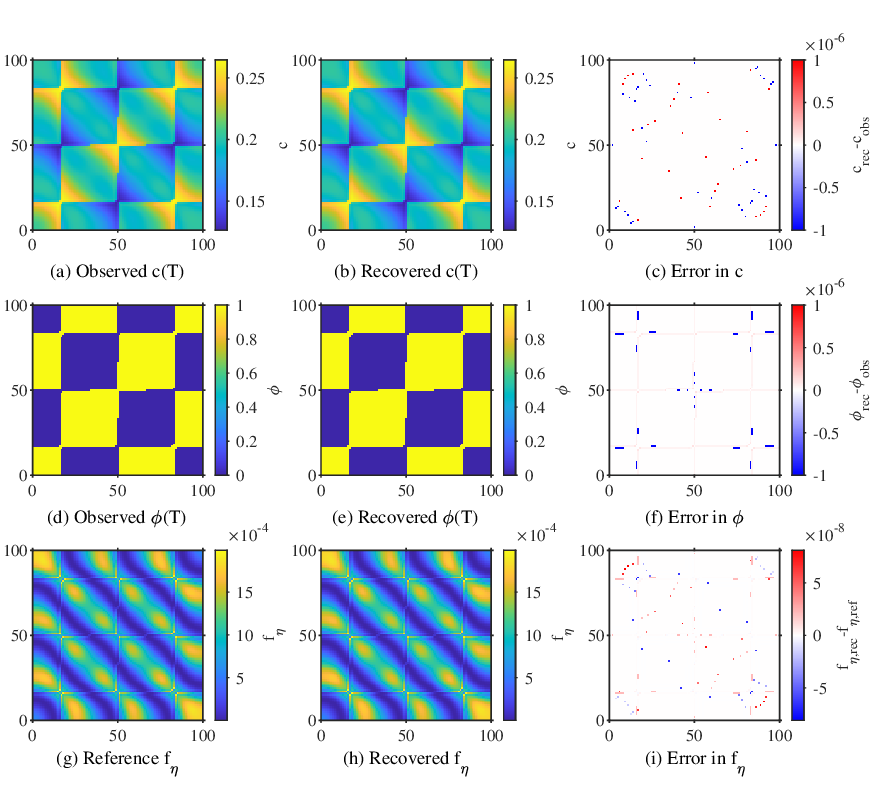}
    \caption{Example 2 with noiseless terminal data. Panels (a,d) show the observed $c$ and $\phi$, (b,e) the reconstructed terminal fields, (c,f) the data residuals, (g) the reference terminal potential density field $f_{\eta,h}^{\rm ref}$, (h) the reconstructed terminal potential density field $f_{\eta,h}^{\rm rec}$, and (i) their difference.}
    \label{fig:eta_noiseless_1}
\end{figure}

\paragraph{Noisy data.}
\label{subsec:numerics_eta_noise}

Gaussian perturbations are added to the terminal fields. Their noise levels are
$\delta_{h,0}=\|\zeta_h^\delta\|_{L^2(\Omega)^2}=9.996\times10^{-3}$ and
$\delta_{h,H}=\|\zeta_h^\delta\|_{\YH}=2.279\times10^{-2}$.
\Cref{fig:eta_noise_2} shows the noisy observations and the reconstruction. The weighted residuals are reported in \cref{tab:eta_field_errors}.

\begin{figure}[H]
    \centering
    \includegraphics[width=0.63\linewidth]{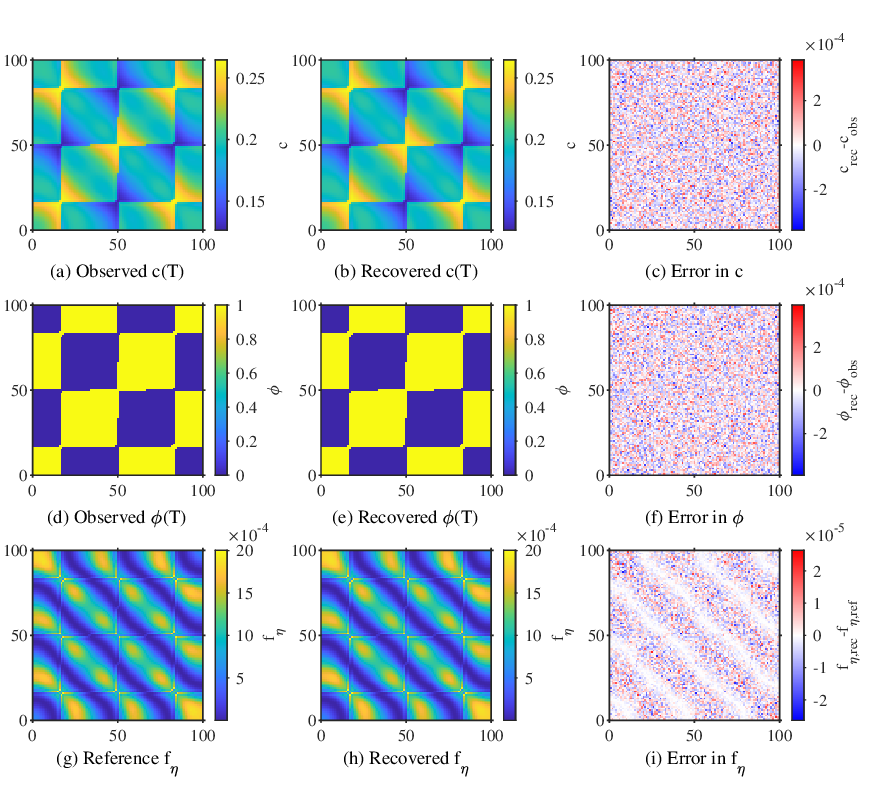}
    \caption{Example 2 with noisy terminal data. Panels (a,d) show the observed $c$ and $\phi$, (b,e) the reconstructed terminal fields, (c,f) the data residuals, (g) the reference terminal potential density field $f_{\eta,h}^{\rm ref}$, (h) the reconstructed terminal potential density field $f_{\eta,h}^{\rm rec}$, and (i) their difference.}
    \label{fig:eta_noise_2}
\end{figure}
\endgroup

\endgroup
\FloatBarrier
\begingroup
\setlength{\parskip}{2pt}
\setlength{\jot}{2pt}
\setlength{\intextsep}{2pt plus 1pt minus 1pt}
\setlength{\abovedisplayskip}{8pt plus 2pt minus 2pt}
\setlength{\belowdisplayskip}{8pt plus 2pt minus 2pt}
\setlength{\belowdisplayshortskip}{4pt plus 1pt minus 1pt}
\captionsetup[table]{skip=2pt}
\begin{table}[H]
\footnotesize
\centering
\caption{Terminal residuals and potential density field errors for Example 2.}
\label{tab:eta_field_errors}
\setlength{\tabcolsep}{3pt}
\begin{adjustbox}{max width=\linewidth}
\begin{tabular}{@{}llccccc@{}}
\toprule
Type & Object & RMSE & $L^2$ norm & Relative $L^2$ & $L^\infty$ norm & Weighted $H^1$\\
\midrule
\multicolumn{7}{@{}l}{Noiseless}\\
Residual & $c_h^N-c_T$ & $6.083\times10^{-8}$ & $6.083\times10^{-6}$ & $3.063\times10^{-7}$ & $1.000\times10^{-6}$ & --\\
Residual & $\phi_h^N-\phi_T$ & $7.002\times10^{-8}$ & $7.002\times10^{-6}$ & $1.003\times10^{-7}$ & $1.000\times10^{-6}$ & --\\
Residual & $(c_h^N,\phi_h^N)-(c_T,\phi_T)$ & $9.275\times10^{-8}$ & $9.275\times10^{-6}$ & $1.277\times10^{-7}$ & $1.001\times10^{-6}$ & $2.014\times10^{-5}$\\
Potential density field & $f_{\eta,h}^{\rm rec}-f_{\eta,h}^{\rm ref}$ & $3.364\times10^{-9}$ & $3.364\times10^{-7}$ & $3.756\times10^{-6}$ & $8.096\times10^{-8}$ & --\\
\midrule
\multicolumn{7}{@{}l}{Noisy}\\
Noise & $\zeta_{c,h}^\delta$ & $7.086\times10^{-5}$ & $7.086\times10^{-3}$ & $3.569\times10^{-4}$ & $3.832\times10^{-4}$ & --\\
Noise & $\zeta_{\phi,h}^\delta$ & $7.051\times10^{-5}$ & $7.051\times10^{-3}$ & $1.010\times10^{-4}$ & $3.925\times10^{-4}$ & --\\
Noise & $\zeta_h^\delta$ & $9.996\times10^{-5}$ & $9.996\times10^{-3}$ & $1.377\times10^{-4}$ & $4.109\times10^{-4}$ & $2.279\times10^{-2}$\\
Residual & $c_h^N-c_T^\delta$ & $7.083\times10^{-5}$ & $7.083\times10^{-3}$ & $3.567\times10^{-4}$ & $3.826\times10^{-4}$ & --\\
Residual & $\phi_h^N-\phi_T^\delta$ & $7.051\times10^{-5}$ & $7.051\times10^{-3}$ & $1.010\times10^{-4}$ & $3.925\times10^{-4}$ & --\\
Residual & $(c_h^N,\phi_h^N)-(c_T^\delta,\phi_T^\delta)$ & $9.994\times10^{-5}$ & $9.994\times10^{-3}$ & $1.376\times10^{-4}$ & $4.115\times10^{-4}$ & $2.279\times10^{-2}$\\
Potential density field & $f_{\eta,h}^{\rm rec}-f_{\eta,h}^{\rm ref}$ & $3.840\times10^{-6}$ & $3.840\times10^{-4}$ & $4.287\times10^{-3}$ & $2.640\times10^{-5}$ & --\\
\bottomrule
\end{tabular}
\end{adjustbox}
\end{table}

\begin{table}[H]
\footnotesize
\centering
\caption{Reconstruction results for $\bmeta$ in Example 2. $\mathrm{RMSE}_{\bmeta}=|\bmeta-\bmeta^\dagger|/\sqrt{4}$. Zero errors marked by $\ast$ denote equality at the precision of the coefficients.}
\label{tab:eta_param_errors}
\setlength{\tabcolsep}{2pt}
\begin{adjustbox}{max width=\linewidth}
\begin{tabular}{@{}clccccc@{}}
\toprule
Data & Parameter & True value & Initial value & Recovered value & Absolute error & Relative error\\
\midrule
Noiseless & $A$ & $1$ & $1.15$ & $1$ & $0^{\ast}$ & $0^{\ast}$\\
Noiseless & $B$ & $1$ & $0.85$ & $1$ & $0^{\ast}$ & $0^{\ast}$\\
Noiseless & $C$ & $50$ & $45$ & $49.99$ & $6.400\times10^{-3}$ & $1.280\times10^{-4}$\\
Noiseless & $\kappa_\phi$ & $0.01$ & $0.015$ & $0.01000$ & $7.000\times10^{-7}$ & $7.000\times10^{-5}$\\
\midrule
Noisy & $A$ & $1$ & $1.15$ & $1$ & $0^{\ast}$ & $0^{\ast}$\\
Noisy & $B$ & $1$ & $0.85$ & $0.9998$ & $1.790\times10^{-4}$ & $1.790\times10^{-4}$\\
Noisy & $C$ & $50$ & $45$ & $52.00$ & $2.003$ & $4.006\times10^{-2}$\\
Noisy & $\kappa_\phi$ & $0.01$ & $0.015$ & $0.01036$ & $3.588\times10^{-4}$ & $3.588\times10^{-2}$\\
\midrule
Noiseless & $\mathrm{RMSE}_{\bmeta}$ & \multicolumn{5}{c}{$3.200\times10^{-3}$, relative parameter error $1.280\times10^{-4}$}\\
Noisy & $\mathrm{RMSE}_{\bmeta}$ & \multicolumn{5}{c}{$1.001$, relative parameter error $4.004\times10^{-2}$}\\
\bottomrule
\end{tabular}
\end{adjustbox}
\end{table}

For noiseless data, the weighted terminal residual is $2.014\times10^{-5}$ and the relative parameter error is $1.280\times10^{-4}$. For noisy data, the joint $L^2$ residual reaches the prescribed noise level in \cref{tab:eta_field_errors}, and the relative errors in $A$ and $B$ are at most $1.790\times10^{-4}$ in \cref{tab:eta_param_errors}.

\subsection{Discrete Gram matrix}
\label{subsec:gram_matrix_diagnostic}

At $\btheta_{\rm rec}=Sq_{\rm rec}$, let $D_c,D_\phi\in\R^{n_h\times p}$ contain the terminal coefficient sensitivities in physical coordinates, where $n_h=\dim V_h$. With $W_c,W_\phi$ the component blocks of $W_0$ for Example~1 and $W_H$ for Example~2,
\[
\begin{gathered}
 G_{\theta,\alpha}=D_\alpha^{\mathsf T}W_\alpha D_\alpha,
 \quad \alpha\in\{c,\phi\},\qquad
 G_\theta=G_{\theta,c}+G_{\theta,\phi}=G_{h,\tau}(\btheta_{\rm rec}),\\
 J_{\rm obs}=\begin{pmatrix}W_c^{1/2}D_cS\\W_\phi^{1/2}D_\phi S\end{pmatrix},\qquad
 G_q=J_{\rm obs}^{\mathsf T}J_{\rm obs}=S^{\mathsf T}G_\theta S.
\end{gathered}
\]
\begin{table}[H]
\footnotesize
\centering
\caption{Joint discrete Gram matrices at the reconstructed parameters. $G_\theta$ for Example~1 and $G_q$ for Example~2.}
\label{tab:gram_matrix_diagnostic}
\setlength{\tabcolsep}{3pt}
\begin{adjustbox}{max width=\linewidth}
\begin{tabular}{@{}llcccc@{}}
\toprule
Problem & Data & Parameter variable & $\lambda_{\min}$ & $\lambda_{\max}$ & $\kappa_2$\\
\midrule
Example~1 & Noiseless & $\bm m$ & $4.077\times10^{-10}$ & $8.997\times10^{-5}$ & $2.207\times10^{5}$\\
Example~1 & Noisy & $\bm m$ & $4.093\times10^{-10}$ & $9.013\times10^{-5}$ & $2.202\times10^{5}$\\
Example~2 & Noiseless & $q$ & $2.445\times10^{-10}$ & $1.361\times10^{-4}$ & $5.565\times10^{5}$\\
Example~2 & Noisy & $q$ & $9.602\times10^{-10}$ & $1.362\times10^{-4}$ & $1.418\times10^{5}$\\
\bottomrule
\end{tabular}
\end{adjustbox}
\end{table}

\Cref{tab:gram_matrix_diagnostic} reports the undamped matrices $G=G_\theta=G_q$ in the $\bm m$ coordinates for Example~1 and $G=G_q$ in the $q$ coordinates for Example~2. The coordinate change preserves rank and positive definiteness, while eigenvalues and condition numbers depend on the scaling. The optimization Jacobian is $J_{\rm opt}=|\Omega|^{-1/2}\operatorname{diag}((c_p-c_m)^{-1}I_{n_h},I_{n_h})J_{\rm obs}$ for Example~1 and $J_{\rm opt}=J_{\rm obs}$ for Example~2.

The positive minimum eigenvalues in
\cref{tab:gram_matrix_diagnostic} indicate that the
joint discrete sensitivity matrices have full column rank
at the reconstructed parameters. Since
$\kappa_2(G)=\kappa_2(J_{\rm obs})^2$ in the corresponding parameter
coordinates, the reported condition numbers reveal
differences in sensitivity among parameter directions.
Together with the reconstruction errors, these spectral
results indicate local identifiability and accurate
parameter recovery for the tested discrete problems.

The initial states in both examples also satisfy the
injectivity condition for the initial response operator
$B_0$. For Example~1, this follows from
\cref{cor:polynomial-initial-excitation}. For Example~2,
the concentration and phase components of $B_0$ have
nontrivial kernels with trivial intersection.
Consequently, \cref{thm:initial-excitation} guarantees
positive definiteness of the joint sensitivity Gram matrix
for sufficiently short observation times.
The spectra in \cref{tab:gram_matrix_diagnostic}
provide the corresponding numerical rank diagnostics at the prescribed terminal time $T=10$. Together with the parameter and potential errors, these results are consistent with the local stability and reconstruction analysis. 

\iffalse
Positive eigenvalues in \cref{tab:gram_matrix_diagnostic} confirm that $J_{\rm obs}$ has full column rank. Since $\kappa_2(G)=\kappa_2(J_{\rm obs})^2$, the condition numbers quantify directional sensitivity, and the reconstruction errors support local numerical stability. Both Neumann-compatible initial states make $B_0$ injective. \Cref{cor:polynomial-initial-excitation} applies to Example~1. In Example~2, polynomial independence along the common cosine mode separates $A,B$ through the concentration response and $C,\kappa_\phi$ through the phase response. Thus \cref{thm:initial-excitation} gives positive definiteness of the joint sensitivity Gram matrix for sufficiently short observation times.

For Example~1, $c_0$ is nonconstant, with $Q(c_0)>0$ and $\nabla\phi_0\ne0$ near $(25,25)$, as required by \cref{cor:polynomial-initial-excitation}. For Example~2, coefficient comparison in \cref{eq:initial-excitation-operator} gives the concentration and phase response kernels $\operatorname{span}\{e_3,e_4\}$ and $\operatorname{span}\{(1,1,-3(c_p-c_m),0)^{\mathsf T}\}$, respectively, in the physical $(A,B,C,\kappa_\phi)$ coordinates. Each component of the initial response has a nontrivial kernel, whereas their intersection is trivial. The joint initial response therefore identifies all four parameter directions for the prescribed initial states.  
\fi

\endgroup
\section{Conclusions}
\label{sec:conclusion}
We have established local Lipschitz stability for recovering a shared potential from both terminal states of a coupled CH--AC system. Injectivity of the initial response operator $B_0$ gives a positive definite joint sensitivity Gram matrix for sufficiently small observation times. Explicit initial data conditions ensure injectivity for the polynomial class. The analysis relates explicit conditions on the initial states to the joint terminal sensitivity and to local stability that is uniform with respect to the discretization. 

Under the stated regularity and discretization assumptions, uniform approximation of the terminal observation map and its derivative preserves local stability on a common parameter neighborhood. The reconstruction bound separates data noise, discretization error, and residual minimization error. Numerical results demonstrate coefficient recovery, and Gram spectra quantify directional sensitivity.
The framework can also be adapted to inverse problems for coupled phase field models with
similar gradient flow structures and observation settings.

\appendix
\begingroup
\setlength{\parskip}{2pt}
\setlength{\jot}{2pt}
\setlength{\abovedisplayskip}{8pt plus 2pt minus 2pt}
\setlength{\belowdisplayskip}{8pt plus 2pt minus 2pt}
\setlength{\belowdisplayshortskip}{4pt plus 1pt minus 1pt}
\section{Estimates for the discrete observation and sensitivity maps}

\subsection{Observation map estimate}
\label{app:state-consistency}

Fix $\btheta\in\overline U_\dagger$ and write $u^n=u(t_n)$. Define $R_h:H^1(\Omega)\to V_h$ and $A_h:V_h\to V_h$ by
\[
 (\nabla R_hu,\nabla v_h)=(\nabla u,\nabla v_h),\quad
 \int_\Omega R_hu=\int_\Omega u,\qquad
 (A_hv_h,w_h)=(\nabla v_h,\nabla w_h).
\]
Let $P_h$ be the $L^2$ projection onto $V_h$, which is $H^1$ stable on the quasi-uniform meshes considered here. Fractional powers of $A_h$ are defined spectrally. For every state or sensitivity variable, set
\[
 \vartheta_u^n=u_h^n-R_hu^n,\qquad \rho_u^n=R_hu^n-u^n,
 \qquad r_u^n=D_\tau R_hu^n-\partial_tu^n.
\]
The last definition is used for $u\in\mathscr V=\{c,\phi,z_i,\chi_i:1\le i\le p\}$. Let $\mathscr W=\{\mu,\xi_i:1\le i\le p\}$. With $\norm{\cdot}_0=\norm{\cdot}_{L^2}$ and $\norm{\cdot}_1=\norm{\cdot}_{H^1}$, define
\[
 \mathcal R_{j,n}^2=
 \sum_{u\in\mathscr V}\left(\norm{r_u^n}_0^2+
 \norm{\rho_u^{n-1}}_j^2+\norm{u^n-u^{n-1}}_j^2\right)
 +\sum_{w\in\mathscr W}\norm{\rho_w^n}_j^2,\qquad j=0,1.
\]
The stated regularity and the Ritz estimates give
\begin{equation}
\label{eq:appendix-defect-sums}
 \max_n\bigl(\norm{\rho_u^n}_0+h\norm{\rho_u^n}_1\bigr)\le Ch^2,
 \qquad \tau\sum_{n=1}^N\mathcal R_{j,n}^2\le C(h^{4-2j}+\tau^2).
\end{equation}
Indeed, $r_u^n=D_\tau\rho_u^n+D_\tau u^n-\partial_tu^n$, and integration over each time interval gives
\[
 \tau\sum_n\norm{D_\tau\rho_u^n}_0^2\le Ch^4\norm{\partial_tu}_{L^2(H^2)}^2,
 \quad \tau\sum_n\norm{D_\tau u^n-\partial_tu^n}_0^2
 \le C\tau^2\norm{\partial_{tt}u}_{L^2(L^2)}^2.
\]
The lag terms satisfy $\tau\sum_n\norm{u^n-u^{n-1}}_j^2\le\tau^2\norm{\partial_tu}_{L^2(H^j)}^2$.

Write $U=(c,\phi)$, $U_h=(c_h,\phi_h)$, $\vartheta_U=(\vartheta_c,\vartheta_\phi)$, $g_\alpha(U)=\widehat f^R_\alpha(U;\btheta)$, and
$Q_\alpha^n=g_\alpha(U_h^{n-1})-g_\alpha(U^n)-\mathbf1_{\{\alpha=c\}}\rho_\mu^n$.
Subtraction and Ritz orthogonality give, for $v_h,w_h,s_h\in V_h$,
\begin{equation}
\label{eq:appendix-state-errors}
\begin{aligned}
 (D_\tau\vartheta_c^n,v_h)+M(\nabla\vartheta_\mu^n,\nabla v_h)&=-(r_c^n,v_h),\\
 (\vartheta_\mu^n,w_h)-\kappa_c(\nabla\vartheta_c^n,\nabla w_h)&=(Q_c^n,w_h),\\
 (D_\tau\vartheta_\phi^n,s_h)+L\kappa_\phi(\nabla\vartheta_\phi^n,\nabla s_h)
 &=-L(Q_\phi^n,s_h)-(r_\phi^n,s_h).
\end{aligned}
\end{equation}
For $v,w\in V_h$, introduce
\[
\begin{aligned}
 E_0(v,w)&=\norm v_0^2+\norm w_0^2,
 &D_0(v,w)&=\norm{A_hv}_0^2+\norm{\nabla w}_0^2,\\
 E_1(v,w)&=E_0(v,w)+\norm{\nabla v}_0^2+\norm{\nabla w}_0^2,
 &D_1(v,w)&=D_0(v,w)+\norm{A_h^{3/2}v}_0^2+\norm{A_hw}_0^2,
\end{aligned}
\]
and set $E_{{\rm f},j}^n=E_j(\vartheta_c^n,\vartheta_\phi^n)$ and $D_{{\rm f},j}^n=D_j(\vartheta_c^n,\vartheta_\phi^n)$. The chain rule, $H^1\hookrightarrow L^4$, and the continuous $H^2$ bound give
\[
 \norm{Q_c^n}_j+\norm{Q_\phi^n}_j
 \le C\bigl((E_{{\rm f},j}^{n-1})^{1/2}+\mathcal R_{j,n}\bigr),\qquad j=0,1.
\]
Eliminate $\vartheta_\mu^n$ in \cref{eq:appendix-state-errors} and test the resulting equations by $(\vartheta_c^n,\vartheta_\phi^n)$, adding the tests $(A_h\vartheta_c^n,A_h\vartheta_\phi^n)$ for $j=1$. In particular,
\[
 |(A_h^{j/2}P_hQ_c^n,A_h^{1+j/2}\vartheta_c^n)|
 \le\epsilon\norm{A_h^{1+j/2}\vartheta_c^n}_0^2+C_\epsilon\norm{Q_c^n}_j^2.
\]
The time defects require only their $L^2$ norms in both tests. Young's inequality and the polarization identity yield, after absorbing the energy terms at the current time level for $\tau\le\tau_{\rm CFL}$,
\begin{equation}
\label{eq:appendix-forward-recursion}
 E_{{\rm f},j}^n-E_{{\rm f},j}^{n-1}+\gamma\tau D_{{\rm f},j}^n
 \le C\tau E_{{\rm f},j}^{n-1}+C\tau\mathcal R_{j,n}^2,
 \qquad j=0,1,
\end{equation}
with $\gamma>0$. Since $E_{{\rm f},j}^0=0$, discrete Gronwall and \cref{eq:appendix-defect-sums} imply
\begin{equation}
\label{eq:appendix-forward-bound}
 \max_nE_{{\rm f},j}^n+\tau\sum_nD_{{\rm f},j}^n
 \le C(h^{4-2j}+\tau^2).
\end{equation}
Adding the projection errors proves the asserted rates for the observation map.

\subsection{Sensitivity map estimate}
\label{app:sensitivity-consistency}

Let $(z_{i,h}^n,\xi_{i,h}^n,\chi_{i,h}^n)=\partial_{\theta_i}(c_h^n,\mu_h^n,\phi_h^n)$, $Z_i=(z_i,\chi_i)$, and $Z_{i,h}=(z_{i,h},\chi_{i,h})$. Define
\[
 H_{\alpha,i}(U,Z)=D_Ug_\alpha(U)Z+\partial_{\theta_i}g_\alpha(U),\qquad
 q_{\alpha,i}^n=H_{\alpha,i}(U_h^{n-1},Z_{i,h}^{n-1})
 -H_{\alpha,i}(U^n,Z_i^n)-\mathbf1_{\{\alpha=c\}}\rho_{\xi_i}^n.
\]
Writing $\kappa_i=\partial_{\theta_i}\kappa_\phi(\btheta)$, differentiation of the scheme gives the error equations
\begin{equation}
\label{eq:appendix-sensitivity-errors}
\begin{aligned}
 (D_\tau\vartheta_{z_i}^n,v_h)+M(\nabla\vartheta_{\xi_i}^n,\nabla v_h)&=-(r_{z_i}^n,v_h),\\
 (\vartheta_{\xi_i}^n,w_h)-\kappa_c(\nabla\vartheta_{z_i}^n,\nabla w_h)&=(q_{c,i}^n,w_h),\\
 (D_\tau\vartheta_{\chi_i}^n,s_h)+L\kappa_\phi(\nabla\vartheta_{\chi_i}^n,\nabla s_h)
 &=-L(q_{\phi,i}^n,s_h)-(r_{\chi_i}^n,s_h)
 -L\kappa_i(\nabla\vartheta_\phi^n,\nabla s_h).
\end{aligned}
\end{equation}
Ritz orthogonality has removed $(\nabla\rho_\phi^n,\nabla s_h)$ from the last term.

Set $E_{{\rm s},i,j}^n=E_j(\vartheta_{z_i}^n,\vartheta_{\chi_i}^n)$ and $D_{{\rm s},i,j}^n=D_j(\vartheta_{z_i}^n,\vartheta_{\chi_i}^n)$. The $L^2$ coefficient estimate uses the continuous $H^2\hookrightarrow L^\infty$ sensitivity bound. For the $H^1$ estimate, \cref{eq:appendix-forward-bound} and the two-dimensional inverse inequality give
\[
 \max_n\norm{U_h^n}_{W^{1,4}}
 \le C+Ch^{-3/2}\max_n\norm{\vartheta_U^n}_0
 \le C+Ch^{-3/2}(h^2+\tau)\le C,
\]
where the last step uses $\tau\le C_{\rm CFL}h^2$. The Ritz part is bounded by comparison with the nodal interpolant and the $H^2$ approximation estimate. In particular, for each bounded coefficient $a=D_Ug_\alpha$,
\[
 \norm{a(U_h)v}_{H^1}\le C(1+\norm{\nabla U_h}_{L^4})\norm v_{H^1}.
\]
Expanding the coefficient difference as $a(U_h)(Z_h-Z)+(a(U_h)-a(U))Z$ and using the continuous $H^2$ bounds for $U,Z$, together with the parameter source difference and the time lags, yields
\[
 \norm{q_{c,i}^n}_j+\norm{q_{\phi,i}^n}_j
 \le C\bigl((E_{{\rm s},i,j}^{n-1})^{1/2}
 +(E_{{\rm f},j}^{n-1})^{1/2}+\mathcal R_{j,n}\bigr),\qquad j=0,1.
\]
The tests used for \cref{eq:appendix-forward-recursion} now give
\begin{equation}
\label{eq:appendix-sensitivity-recursion}
 E_{{\rm s},i,j}^n-E_{{\rm s},i,j}^{n-1}+\gamma\tau D_{{\rm s},i,j}^n
 \le C\tau\bigl(E_{{\rm s},i,j}^{n-1}+E_{{\rm f},j}^{n-1}+\mathcal R_{j,n}^2\bigr)
 +C\tau D_{{\rm f},j}^n.
\end{equation}
Indeed, the $\kappa_i$ term at the current time level is bounded by
$\epsilon\norm{\nabla\vartheta_{\chi_i}^n}_0^2+C_\epsilon\norm{\nabla\vartheta_\phi^n}_0^2$ in the $L^2$ test, and by $\epsilon\norm{A_h\vartheta_{\chi_i}^n}_0^2+C_\epsilon\norm{A_h\vartheta_\phi^n}_0^2$ in the additional $H^1$ test.
Choose $a>0$ with $a\gamma>C$ and add $a$ times \cref{eq:appendix-forward-recursion} to \cref{eq:appendix-sensitivity-recursion}. The forward dissipation absorbs the last term, giving a closed recursion for $E_{{\rm s},i,j}^n+aE_{{\rm f},j}^n$. Its initial value is zero, so \cref{eq:appendix-defect-sums} and discrete Gronwall give
\[
 \max_nE_{{\rm s},i,j}^n\le C(h^{4-2j}+\tau^2),\qquad j=0,1.
\]
Adding the Ritz errors proves the sensitivity rates $h^2+\tau$ in $L^2$ and $h+\tau$ in $H^1$. The constants are uniform on $\overline U_\dagger$ by the assumed regularity, uniform ellipticity, and bounded extension derivatives. Summing the squared coordinate estimates over the fixed finite dimension $p$ proves the derivative estimate in \cref{thm:discrete_inverse_map_error}.

\endgroup
\section*{Acknowledgements}
This work was partially supported by the Fundamental and Interdisciplinary Disciplines Breakthrough Plan of the Ministry of Education of China (JYB2025XDXM805), the National Natural Science Foundation of China (Nos. 12525112 and 12526615), and the Open Research Project of the Innovation Center of Yangtze River Delta, Zhejiang University.
\bibliographystyle{elsarticle-num}
\bibliography{inv}

\end{document}